\documentclass[11pt,reqno]{amsart}

\usepackage[a4paper,margin=24mm]{geometry}
\usepackage{amsmath,amssymb,amsthm,mathtools}
\usepackage{microtype}
\usepackage{needspace}
\usepackage{xcolor}
\usepackage{hyperref}

\hypersetup{hidelinks}

\allowdisplaybreaks

\numberwithin{equation}{section}

\theoremstyle{plain}
\newtheorem{theorem}{Theorem}[section]

\newtheorem{lemma}[theorem]{Lemma}

\theoremstyle{remark}

\newcommand{\D}{\mathbb{D}}
\newcommand{\Dir}{\mathcal{D}}
\newcommand{\T}{\partial\mathbb{D}}
\newcommand{\C}{\mathbb{C}}

\newcommand{\B}{\mathcal{B}}
\newcommand{\BMOA}{\mathrm{BMOA}}

\DeclareMathOperator{\sech}{sech}
\theoremstyle{definition}

\title[Hilbert Matrix Operators on $Q_p$ and $\Dir$]{Generalized Hilbert Matrix Operators on $Q_p$ Spaces and the Dirichlet Space}

\author{Wujun Cao, Songxiao Li  and Mengmeng Zhou }
	
 \address{Wujun Cao: Department of Mathematics, Shantou University, 515063, Shantou, Guangdong, P.R. China.}
\email{24wjcao@stu.edu.cn}

\address{Songxiao Li\\   Department of Mathematics, Shantou University, Shantou 515063, Guangdong, P.R. China.  }
\email{jyulsx@163.com}

 \thanks{Corresponding author: Songxiao Li.}

\address{Mengmeng Zhou\\   Department of Mathematics, Shantou University, Shantou 515063, Guangdong, P.R. China.  }
\email{25mmzhou@stu.edu.cn}


\begin{document}

\begin{abstract}
Let $\mu$ be a finite positive Borel measure on $[0,1)$ and let $\Gamma_\mu$ be the generalized Hilbert matrix operator induced by the corresponding shifted Hausdorff matrix, whose entries come from the $\mu$-moments. This operator formally defines
$$
\Gamma_\mu f(z)=\sum_{n=0}^{\infty}\left(\sum_{k=0}^{\infty}\gamma_{n,k}a_k\right)z^n
$$
on analytic functions $f(z)=\sum_{k=0}^{\infty}a_kz^k$ in the unit disk $\D$. We study $\Gamma_\mu$ on $Q_p$ spaces. $\Gamma_\mu$ is bounded on $Q_p$ if and only if both its inverse and logarithmic moments are finite; its operator norm is then comparable to the sum of these moments. Moreover, $\Gamma_\mu$ is compact on $Q_p$ if and only if $\mu=0$. We compute the exact essential norm of $\Gamma_\mu$ on every $Q_p$ space and the exact operator norm for the standard Bloch norm. On the classical Dirichlet space $\Dir$, the inverse moment and the logarithmic energy of $\mu$ characterize boundedness, and the essential norm equals the inverse moment.

\end{abstract}

\maketitle

\section{Introduction}\label{sec:intro}

% The Introduction is devoted to the historical development of Hilbert-type
% matrices and their extensions.

Let $\D=\{z\in\C:|z|<1\}$ denote the open unit disk in the complex plane and $H(\D)$ be the space of analytic functions on $\D$. Let $\mu$ be a finite positive Borel measure on $[0,1)$. Following the construction in~\cite{Bellavita2024PAMS}, the definition for $n,k\geq0$ is
\begin{equation}\label{eq:def-moments}
\gamma_{n,k}=\binom{n+k}{k}\int_{[0,1)}t^k(1-t)^n\,d\mu(t).
\end{equation}
The matrix $\Gamma_\mu=(\gamma_{n,k})_{n,k\geq0}$ is referred to as the shifted Hausdorff matrix, which naturally induces the generalized Hilbert matrix operator $\Gamma_\mu$ on analytic functions. To be precise, for $f(z)=\sum_{k=0}^{\infty}a_kz^k\in H(\D)$, this operator acts as
\begin{equation}\label{eq:def-Hmu}
\Gamma_\mu f(z)=\sum_{n=0}^{\infty}\left(\sum_{k=0}^{\infty}\gamma_{n,k}a_k\right)z^n,
\end{equation}
whenever the right-hand side makes sense and defines an analytic function in $\D$. As established in \cite{Bellavita2024PAMS}, the generalized Hilbert matrix operator admits the integral representation
\begin{equation*}
\Gamma_\mu f(z)=\int_{[0,1)}T_t f(z)\,d\mu(t),
\end{equation*}
where 
\begin{equation*}
\phi_t(z)=\frac{t}{1-(1-t)z},\qquad
T_t f(z)=\frac{f(\phi_t(z))}{1-(1-t)z}.
\end{equation*}
For $0<t<1$, the map $\phi_t$ is a univalent self-map of $\D$ that fixes the boundary point $1$.

The classical Hilbert matrix appears as a particular case of this construction. In fact, if $\mu$ is the Lebesgue measure on $[0,1)$, then the beta integral gives
\[
\gamma_{n,k}=\binom{n+k}{k}\int_0^1t^k(1-t)^n\,dt=\frac{1}{n+k+1}.
\]
Thus $\Gamma_\mu$ becomes the classical Hilbert matrix $H=(1/(n+k+1))_{n,k\geq0}$, and $\Gamma_\mu$ reduces to the classical Hilbert matrix operator
\[
\mathcal H f(z)=\sum_{n=0}^{\infty}\left(\sum_{k=0}^{\infty}\frac{a_k}{n+k+1}\right)z^n.
\]
Whenever the integral is well defined, this operator has the representation
\[
\mathcal H f(z)=\int_0^1\frac{f(t)}{1-tz}\,dt.
\]
Diamantopoulos and Siskakis~\cite{DiamantopoulosSiskakis2000} established its boundedness on the Hardy spaces $H^p$ for $1<p<\infty$. Dostani\'c, Jevti\'c, and Vukoti\'c~\cite{DostanicJevticVukotic2008} obtained its exact norm on Hardy and Bergman spaces. The action of the Hilbert matrix on Bergman spaces and Bergman-type spaces was investigated by Diamantopoulos~\cite{Diamantopoulos2004}, Jevti\'c and Karapetrovi\'c~\cite{JevticKarapetrovic2017}, Bo\v zin and Karapetrovi\'c~\cite{BozinKarapetrovic2018}, and Dai~\cite{Dai2024}. Lanu\v{c}ha, Nowak, and Pavlovi\'c considered related questions on other spaces of analytic functions~\cite{LanuchaNowakPavlovic2012}. Bellavita and Stylogiannis~\cite{BellavitaStylogiannis2025} studied the Hilbert matrix operator between conformally invariant spaces, and Hu and Ye~\cite{HuYe2025} estimated its norm between further spaces of analytic functions.

Set
\[
\mu_n=\int_{[0,1)}t^n\,d\mu(t),\qquad n\geq0,
\]
and form the moment Hankel matrix $\mathcal H_\mu=(\mu_{n+k})_{n,k\geq0}$. The associated operator is formally defined by
\[
\mathcal H_\mu f(z)=\sum_{n=0}^{\infty}\left(\sum_{k=0}^{\infty}\mu_{n+k}a_k\right)z^n,
\]
and admits the integral representation
\[
\mathcal H_\mu f(z)=\int_{[0,1)}\frac{f(t)}{1-tz}\,d\mu(t),
\]
whenever the interchange is justified. Chatzifountas, Girela, and Pel\'aez~\cite{Chatzifountas2014} studied generalized Hilbert matrices of this Hankel type on Hardy spaces. Girela and Merch\'an~\cite{Girela2018} developed the theory on conformally invariant spaces, including the Bloch space, BMOA, analytic Besov spaces, and the $Q_s$ spaces. 

Galanopoulos and Pel\'aez~\cite{GP2010} studied moment Hankel matrices on Hardy and Bergman spaces. Essential norm estimates for Hankel-type generalized Hilbert matrices from Bloch-type spaces to $\BMOA$ and the Bloch space were also obtained by Li and Zhou~\cite{LZ2018}. Unlike $\mathcal H_\mu$, which evaluates $f$ on $[0,1)$, the shifted Hausdorff operator $\Gamma_\mu$ averages weighted composition operators.

Given a finite positive Borel measure $\mu$ on $[0,1)$, the associated Hausdorff matrix is the lower triangular matrix $K_\mu=(c_{n,k})_{n,k\geq0}$, where
\[
c_{n,k}=\binom nk\int_{[0,1)}t^k(1-t)^{n-k}\,d\mu(t),\qquad 0\leq k\leq n.
\]
Galanopoulos and Siskakis~\cite{GalanopoulosSiskakis2001} and Galanopoulos and Papadimitrakis~\cite{GalanopoulosPapadimitrakis2006} studied Hausdorff matrices and their actions on analytic function spaces. When $\mu$ is Lebesgue measure, $K_\mu$ is the classical Ces\`aro matrix. Starting from $K_\mu$, one may erase its zero entries and shift each column upward to its first nonzero position. This operation produces the shifted Hausdorff matrix
\[
\gamma_{n,k}=c_{n+k,k}=\binom{n+k}{k}\int_{[0,1)}t^k(1-t)^n\,d\mu(t),
\]
which is the matrix in~\eqref{eq:def-moments}. For Lebesgue measure it reduces to the classical Hilbert matrix.

Bellavita, Chalmoukis, Daskalogiannis, and Stylogiannis~\cite{Bellavita2024PAMS} developed the operator theory of these shifted Hausdorff matrices. They showed that the shifted Hausdorff matrix is Hankel only when the measure is a constant multiple of Lebesgue measure. They also obtained necessary and sufficient conditions for boundedness on the Hardy spaces $H^p$ for $1\leq p<\infty$, computed the exact operator norm for $2\leq p<\infty$, and investigated compactness and complete continuity. Bellavita, Daskalogiannis, Miihkinen, Norrbo, Stylogiannis, and Virtanen~\cite{Bellavita2025JFA} later extended this work to Bergman spaces.

%The latter work treats the exact norm on Bergman spaces $A^p$ for $p>2$ and gives further results on weighted Bergman and Hardy spaces under suitable hypotheses. Here we study boundedness, compactness, and operator norms on the conformally invariant scale $Q_p$, and obtain exact operator norm and essential norm formulas on the Bloch space.

Fix $p > 0$. Let $dA(z) = \frac{1}{\pi}dx\,dy$ be the normalized area measure on $\D$, let $\varphi_a(z) = \frac{a-z}{1-\bar{a}z}$ ($a \in \D$), and let $g(z,a) = \log\frac{1}{|\varphi_a(z)|}$ be the Green function of $\D$. The space $Q_p$ consists of all $f \in H(\D)$ with finite norm
\begin{equation}\label{eq:def-Qp-norm}
\|f\|_{Q_p} = |f(0)| + \|f\|_{Q_p,*} < \infty,
\end{equation}
where
\begin{equation*}
\|f\|_{Q_p,*}=\sup_{a\in\D} \left(\int_\D |f'(z)|^2g(z,a)^p\,dA(z)\right)^{1/2}
\end{equation*}
For every $p>0$, an equivalent norm on $Q_p$ is
\begin{equation}\label{eq:Qp-equiv-norm}
\|f\|_{Q_p}\asymp_p |f(0)|+
\sup_{a\in\D}
\left(
\int_\D |f'(z)|^2
(1-|\varphi_a(z)|^2)^p\,dA(z)
\right)^{1/2}.
\end{equation}
We also recall the Bloch space (see \cite{Zhu2007})
\[
\mathcal B=
\left\{
f\in H(\mathbb D):
\sup_{z\in\mathbb D}(1-|z|^2)|f'(z)|<\infty
\right\},
\]
equipped with the norm
\begin{equation}\label{eq:Bloch-norm}
\|f\|_{\B}
=
|f(0)|+\|f\|_{\B,*},
\end{equation}
where
\begin{equation*}
\|f\|_{\B,*}=\sup_{z\in\D}(1-|z|^2)|f'(z)|.
\end{equation*}
For \(h\in H(\mathbb D)\) and \(0<r<1\), we define
\[
M_2(r,h)
=
\left(
\frac{1}{2\pi}
\int_0^{2\pi}|h(re^{i\theta})|^2\,d\theta
\right)^{1/2}.
\]
The Hardy space \(H^2\) consists of all functions
\(h\in H(\mathbb D)\) satisfying
\[
\sup_{0<r<1}M_2(r,h)<\infty.
\]
Its norm is
\[
\|h\|_{H^2}
=
\sup_{0<r<1}M_2(r,h).
\]
The space $\BMOA$ consists of all functions
$f\in H^2$ satisfying
\[
\sup_{a\in\D}
\|f\circ\varphi_a-f(a)\|_{H^2}<\infty.
\]
We use the following norm on $\BMOA$:
\begin{equation}\label{eq:BMOA-norm}
\|f\|_{\BMOA}
=
|f(0)|+
\sup_{a\in\D}
\|f\circ\varphi_a-f(a)\|_{H^2}.
\end{equation}
Standard $Q_p$ theory
\cite{AulaskariXiaoZhao1995,Xiao2006,WulanZhu2017}
gives the identifications
\begin{equation}\label{eq:Qp-identifications}
Q_1=\BMOA,\qquad Q_p=\B\quad (p>1),
\end{equation}
where the norm in~\eqref{eq:def-Qp-norm} is equivalent to~\eqref{eq:BMOA-norm} for $p=1$ and to~\eqref{eq:Bloch-norm} for $p>1$.

For an analytic function $f(z)=\sum_{k\ge0}a_k z^k$, its Dirichlet integral
with respect to the normalized area measure $dA$ is
\begin{equation}\label{eq:Dir-int}
 \Dir(f)=\int_{\D}|f'(z)|^2\,dA(z)=\sum_{k=1}^{\infty}k\,|a_k|^2.
\end{equation}
The classical Dirichlet space $\Dir$ consists of all $f\in H(\D)$ with $\Dir(f)<\infty$, equipped with the norm
\begin{equation}\label{eq:Dir-norm}
 \|f\|_{\Dir}
 =\bigl(\|f\|_{H^2}^2+\Dir(f)\bigr)^{1/2}
 =\left(\sum_{k=0}^{\infty}(k+1)\,|a_k|^2\right)^{1/2}.
\end{equation}
The norm in~\eqref{eq:Dir-norm} is equivalent to
the usual Dirichlet norm
\[
\|f\|_{\Dir,0}
:=\bigl(|f(0)|^2+\Dir(f)\bigr)^{1/2}.
\]
Indeed, since $k\leq k+1\leq 2k$ for $k\geq1$,
we have
\[
\|f\|_{\Dir,0}
\leq\|f\|_{\Dir}
\leq\sqrt{2}\,\|f\|_{\Dir,0}.
\]
The choice of the norm in~\eqref{eq:Dir-norm}
is particularly convenient for our purposes,
since it yields the identity
\[
\Dir(zf)=\|f\|_{\Dir}^2,
\]
which plays a key role in the computation of
the exact essential norm of $\Gamma_\mu$.
With the inner product
\[
 \langle f,g\rangle_{\Dir}=\sum_{k=0}^{\infty}(k+1)a_k\overline{b_k}
\]
for $f(z)=\sum_{k\ge0}a_k z^k$ and $g(z)=\sum_{k\ge0}b_k z^k$,
$\Dir$ is a reproducing kernel Hilbert space. For background, see the
monographs of El-Fallah, Kellay, Mashreghi, and Ransford~\cite{EKMR2014}
and Arcozzi, Rochberg, Sawyer, and Wick~\cite{ARSW2019}. For the norm
in~\eqref{eq:Dir-norm}, the reproducing kernel is
\begin{equation*}
 k_w(z)=\sum_{k=0}^{\infty}\frac{(z\overline{w})^k}{k+1}
 =\begin{cases}
  \dfrac{1}{z\overline{w}}\log\dfrac{1}{1-z\overline{w}}, & z\overline{w}\neq 0,\\[6pt]
  1, & z\overline{w}=0,
 \end{cases}
\end{equation*}
so that $f(w)=\langle f,k_w\rangle_{\Dir}$ for all $f\in\Dir$ and $w\in\D$. We use the Hilbert norm~\eqref{eq:Dir-norm} in all Dirichlet space statements.

The $Q_p$ spaces form a classical scale of conformally invariant spaces. Aulaskari, Xiao, Zhao, and others~\cite{AulaskariXiaoZhao1995,AulaskariStegengaXiao1996,Xiao2006,WulanZhu2017} developed their relationship with BMOA, the Bloch space, and Carleson-measure characterizations. On this scale, Girela and Merch\'an~\cite{Girela2018} studied Hankel-type operators, and Bellavita and Stylogiannis~\cite{BellavitaStylogiannis2025} recently studied the classical Hilbert matrix operator between conformally invariant spaces.

For Banach spaces $X$ and $Y$, let $\mathcal{L}(X,Y)$ denote the space of
bounded linear operators from $X$ to $Y$. For $T\in\mathcal{L}(X,Y)$,
the essential norm of $T$ is
$$
\|T\|_{e,X\to Y}
=\inf\left\{
\|T-K\|_{X\to Y}:
K\in\mathcal{L}(X,Y)\text{ is compact}
\right\}.
$$
In particular, $T$ is compact if and only if $\|T\|_{e,X\to Y}=0$.

The main result is as follows.

\begin{theorem}\label{thm:Hmu-main}
Let $\mu$ be a finite positive Borel measure on $[0,1)$ and $p > 0$. The generalized Hilbert matrix operator $\Gamma_\mu$ is bounded on $Q_p$ if and only if
\begin{equation}\label{eq:Hmu-bounded-cond}
\int_{[0,1)} \frac{1}{t}\,d\mu(t) + \int_{[0,1)} \log\frac{e}{1-t}\,d\mu(t) < \infty,
\end{equation}
and $\Gamma_\mu$ is compact on $Q_p$ if and only if $\mu = 0$. When $\Gamma_\mu$ is bounded,
\begin{equation}\label{eq:Hmu-norm}
\|\Gamma_\mu\|_{Q_p\to Q_p} \asymp_p \int_{[0,1)} \frac{1}{t}\,d\mu(t) + \int_{[0,1)} \log\frac{e}{1-t}\,d\mu(t).
\end{equation}
If $\Gamma_\mu$ is bounded on $Q_p$, equivalently if~\eqref{eq:Hmu-bounded-cond} holds, then
\begin{equation}\label{eq:Hmu-ess-norm}
\|\Gamma_\mu\|_{e,Q_p}
=\int_{(0,1)}\frac{1}{t}\,d\mu(t).
\end{equation}
\end{theorem}

The next theorem gives the exact operator norm of $\Gamma_\mu$ on the Bloch space, equipped with the norm~\eqref{eq:Bloch-norm}.

\begin{theorem}\label{thm:gamma-bloch}
Let $\mu$ be a finite positive Borel measure on $[0,1)$ satisfying
\eqref{eq:Hmu-bounded-cond}.  For every $p>1$, the spaces $Q_p$ and
$\B$ coincide as sets and have equivalent norms.  With respect to the
Bloch norm~\eqref{eq:Bloch-norm}, the essential norm of $\Gamma_\mu$ is
\begin{equation}\label{eq:gamma-bloch-ess}
  \|\Gamma_\mu\|_{e,\B}=\int_{(0,1)}\frac{1}{t}\,d\mu(t).
\end{equation}
Moreover, the function $A(z)=\frac12\log\frac{1+z}{1-z}$ has Bloch norm one
and attains the operator norm of $\Gamma_\mu$. More precisely,
\begin{equation}\label{eq:gamma-bloch-norm}
\begin{aligned}
  \|\Gamma_\mu\|_{\B\to\B}
  &=\|\Gamma_\mu A\|_{\B}\\
  &=\int_{(0,1)} A(t)\,d\mu(t)\\
  &\quad+\sup_{0\le r<1}\int_{(0,1)}
    \left(
      \frac{(1-r^2)(1-t)A(\phi_t(r))}{(1-(1-t)r)^2}
      +\frac{(1+r)\phi_t(r)}{1+t-(1-t)r}
    \right)d\mu(t).
\end{aligned}
\end{equation}
\end{theorem}

With the moments $\mu_k$ from the introduction, the energy of $\mu$ is
\begin{equation*}
 \mathcal{E}(\mu)
 =\int_{[0,1)}\int_{[0,1)}k_s(t)\,d\mu(s)\,d\mu(t)
 =\sum_{k=0}^{\infty}\frac{\mu_k^2}{k+1}.
\end{equation*}
In the Dirichlet space the energy controls evaluation of $\Gamma_\mu f$
at the origin. The inverse moment controls the Dirichlet integral and gives
the same essential norm as in Theorem~\ref{thm:Hmu-main}.

\begin{theorem}\label{thm:main1}
Let $\mu$ be a finite positive Borel measure on $[0,1)$. The operator $\Gamma_\mu$ in~\eqref{eq:def-Hmu} is bounded on $\Dir$ if and only if
\begin{equation}\label{eq:bounded}
 \int_{[0,1)}\frac{1}{t}\,d\mu(t)
 +\left(\int_{[0,1)}\int_{[0,1)}\log\frac{e}{1-st}\,d\mu(s)\,d\mu(t)\right)^{1/2}<\infty,
\end{equation}
and $\Gamma_\mu$ is compact on $\Dir$ if and only if $\mu=0$. When $\Gamma_\mu$ is bounded,
\begin{equation}\label{eq:norm-comp}
 \|\Gamma_\mu\|_{\Dir\to\Dir}
 \asymp\int_{[0,1)}\frac{1}{t}\,d\mu(t)
 +\left(\int_{[0,1)}\int_{[0,1)}\log\frac{e}{1-st}\,d\mu(s)\,d\mu(t)\right)^{1/2}.
\end{equation}
If $\Gamma_\mu$ is bounded on $\Dir$, equivalently if~\eqref{eq:bounded} holds, then
\begin{equation}\label{eq:ess-Dir}
 \|\Gamma_\mu\|_{e,\Dir}=\int_{(0,1)}\frac{1}{t}\,d\mu(t).
\end{equation}
\end{theorem}

The paper is organized as follows. Section~\ref{sec:prelim} presents the preliminary estimates. Section~\ref{sec:proofs} gives the proofs of the main theorems.

Throughout, $f\lesssim g$ means that $f\leq Cg$ for some constant $C>0$, and $f\asymp g$ means that both $f\lesssim g$ and $g\lesssim f$ hold.

\section{Preliminaries}\label{sec:prelim}
$Q_p$ is a Banach space continuously embedded in $\B$. Thus there is a constant $C_p>0$ such that
\begin{equation}\label{eq:Qp-in-Bloch}
\|f\|_{\B}\leq C_p\|f\|_{Q_p},
\qquad f\in Q_p.
\end{equation}
Integrating radially from $0$ to $z \in \D$ along the segment $\zeta = \frac{s}{|z|}z$ ($0 \le s \le |z|$) in the Bloch embedding \eqref{eq:Qp-in-Bloch} gives
\begin{align}
|f(z)| &= \left|f(0) + \int_0^{|z|} f'\Bigl(\frac{s}{|z|}z\Bigr)\frac{z}{|z|}\,ds\right|
\le |f(0)| + \int_0^{|z|} \left|f'\Bigl(\frac{s}{|z|}z\Bigr)\right| ds \nonumber \\
&\le |f(0)| + \|f\|_{\B} \int_0^{|z|} \frac{ds}{1-s^2}
= |f(0)| + \frac{\|f\|_{\B}}{2}\log\frac{1+|z|}{1-|z|} \nonumber \\
&\le \|f\|_{\B} + \|f\|_{\B}\log\frac{1}{1-|z|}
= \|f\|_{\B}\log\frac{e}{1-|z|}
\le C_p \|f\|_{Q_p}\log\frac{e}{1-|z|}. \label{eq:growth-estimate}
\end{align}
Consequently, bounded subsets of $Q_p$ are normal families and convergence in $Q_p$ implies locally uniform convergence on $\D$.

\begin{lemma}\label{lem:mult-by-z}
For $p>0$, multiplication by $z$ defines a bounded
linear operator on $Q_p$, and there is a constant $C_p>0$ such that
\begin{equation}\label{eq:mult-by-z}
\|zf(z)\|_{Q_p}\leq C_p\|f\|_{Q_p}
\end{equation}
for all $f\in Q_p$.
\end{lemma}
\begin{proof}
Let $f\in Q_p$. Since $(zf(z))|_{z=0}=0$ and
$(zf(z))'=f(z)+zf'(z)$, by Minkowski's inequality,
together with $|z|<1$ and
$(1-|\varphi_a(z)|^2)^p\leq 1$, we have for every
$a\in\D$,
\begin{align*}
&\left(\int_\D |f(z) + z f'(z)|^2 (1 - |\varphi_a(z)|^2)^p \,dA(z)\right)^{1/2} \\
&\qquad \le \left(\int_\D |z f'(z)|^2 (1 - |\varphi_a(z)|^2)^p \,dA(z)\right)^{1/2}
+ \left(\int_\D |f(z)|^2 (1 - |\varphi_a(z)|^2)^p \,dA(z)\right)^{1/2} \\
&\qquad \le \left(\int_\D |f'(z)|^2 (1 - |\varphi_a(z)|^2)^p \,dA(z)\right)^{1/2}
+ \left(\int_\D |f(z)|^2 \,dA(z)\right)^{1/2}.
\end{align*}
Using polar coordinates $z = re^{i\theta}$ ($dA(z) = \frac{1}{\pi}r\,dr\,d\theta$) and \eqref{eq:growth-estimate}, the second integral satisfies
\begin{align*}
\int_\D |f(z)|^2 \,dA(z)
&\le C_p^2 \|f\|_{Q_p}^2 \int_0^1 \left(\log\frac{e}{1-r}\right)^2 2r\,dr \\
&\le 2 C_p^2 \|f\|_{Q_p}^2 \int_0^1 \bigl(1 - \log u\bigr)^2 \,du
= 10 C_p^2 \|f\|_{Q_p}^2,
\end{align*}
where we substituted $u = 1 - r$ and used $\int_0^1 (1 - \log u)^2\,du = 1 + 2 + 2 = 5$. Taking the supremum over $a \in \D$ and applying \eqref{eq:Qp-equiv-norm} proves \eqref{eq:mult-by-z}.
\end{proof}

Let $\Lambda_{1/2}^2$ consist of the functions $f\in H(\mathbb D)$ satisfying
\[
\sup_{0<r<1}(1-r)^{1/2}M_2(r,f')<\infty.
\]
Its norm is
\begin{equation*}
\|f\|_{\Lambda_{1/2}^2}
=
|f(0)|+
\sup_{0<r<1}(1-r)^{1/2}M_2(r,f').
\end{equation*}
By Theorem 1.4 in \cite{AulaskariStegengaXiao1996}, $\Lambda_{1/p}^p\subseteq Q_q$ when $1\le p<2/(1-q)$ and $0<q<1$. In particular, taking $p=2$ gives the following lemma. 

\begin{lemma}\label{lem:embeddings}
For every $p>0$, we have a continuous embedding
\[
\Lambda_{1/2}^{2}\hookrightarrow Q_p.
\]
That is,
\begin{equation*}
\|f\|_{Q_p} \lesssim \|f\|_{\Lambda_{1/2}^2}.
\end{equation*}
\end{lemma}

%\begin{proof}
%For $p>1$, the embedding follows from the case $p=1$ and $Q_1\hookrightarrow\B=Q_p$. It suffices to consider $0<p\le1$. Put $d\nu(z) = |f'(z)|^2 (1 - |z|^2)^p\,dA(z)$. For any arc $I \subset \T$ of normalized length $h \in (0,1]$ and the corresponding Carleson square $S(I) = \{re^{i\theta} \in \D : e^{i\theta} \in I,\; 1 - h \le r < 1\}$, using $M_2(r, f')^2 \le \|f\|_{\Lambda_{1/2}^2}^2 (1 - r)^{-1}$ gives
%\begin{align*}
%\nu(S(I))
%&\le 2^{p+1}\int_{1-h}^1 M_2(r, f')^2 (1 - r)^pdr\\
%&\le 2^{p+1}\|f\|_{\Lambda_{1/2}^2}^2 \int_{1-h}^1 (1 - r)^{p-1}dr\\
%&= \frac{2^{p+1}}{p}\|f\|_{\Lambda_{1/2}^2}^2 h^p.
%\end{align*}
%Applying the Carleson-square characterization of $Q_p$ \cite{AulaskariStegengaXiao1996,Xiao2006} together with 
%$$
%1 - |\varphi_a(z)|^2 = \frac{(1-|a|^2)(1-|z|^2)}{|1-\bar{a}z|^2}
%$$
%and \eqref{eq:Qp-equiv-norm} yields $\|f\|_{Q_p} \lesssim_p \|f\|_{\Lambda_{1/2}^2}$.
%\end{proof}

\begin{lemma}\label{lem:test-functions}
For $0 \le r \le 1$, set $\ell_r(z) = \log\frac{e}{1-rz}$ and $\ell(z) = \ell_1(z) = \log\frac{e}{1-z}$. Then $\sup_{0\le r\le 1}\|\ell_r\|_{Q_p} < \infty$ for every $p > 0$. Furthermore, define
\begin{equation}\label{eq:def-fr}
f_r(z) = \frac{\ell_r(z)^2}{\log\frac{e}{1-r}} = \frac{\bigl(\log\frac{e}{1-rz}\bigr)^2}{\log\frac{e}{1-r}}, \qquad \frac{1}{2} < r < 1,
\end{equation}
The family $\{f_r\}_{1/2<r<1}$ is uniformly bounded in $Q_p$ and converges locally uniformly to $0$ on $\D$ as $r \to 1$. 
\end{lemma}

\begin{proof}
All logarithms use the principal analytic branch real on the positive real axis. For $0 \le r \le 1$, we have $\ell_r(0) = 1$ and $\ell_r'(z) = \frac{r}{1-rz} = \sum_{k=0}^\infty r^{k+1} z^k$. By Parseval's identity, for every $0 < s < 1$,
\[
M_2(s, \ell_r')^2
= \frac{1}{2\pi}\int_0^{2\pi} \left|\sum_{k=0}^\infty r^{k+1} s^k e^{ik\theta}\right|^2 d\theta
= \sum_{k=0}^\infty r^{2k+2} s^{2k}
= \frac{r^2}{1 - r^2 s^2}
\le \frac{1}{1 - s^2}.
\]
Multiplying by $1 - s$ gives 
$$
(1-s)M_2(s, \ell_r')^2 \le \frac{1-s}{1-s^2} = \frac{1}{1+s} \le 1,
$$
and hence $\|\ell_r\|_{\Lambda_{1/2}^2} \le 2$ for all $0 \le r \le 1$. Lemma \ref{lem:embeddings} therefore gives $\sup_{0\le r\le 1}\|\ell_r\|_{Q_p} \le C_p < \infty$.

Next, let $1/2 < r < 1$ and $z \in \D$. The triangle inequality gives 
$$
1 - r \le 1 - r|z| \le |1 - rz| < 1 + r < 2.
$$
Moreover, $\Re(1-rz) = 1 - r\Re z > 1 - r > 0$, and thus $|\arg(1-rz)| < \pi/2$. Then
\begin{equation*}
1 - \log 2 < \Re\ell_r(z) = \log\frac{e}{|1-rz|} \le \log\frac{e}{1-r},
\end{equation*}
and
\begin{equation*}
|\Im\ell_r(z)| = |\arg(1-rz)| < \frac{\pi}{2}.
\end{equation*}
Since $\log\frac{e}{1-r} > 1$, we obtain
\[
|\ell_r(z)| \le |\Re\ell_r(z)| + |\Im\ell_r(z)| \le \log\frac{e}{1-r} + \frac{\pi}{2} \le \Bigl(1 + \frac{\pi}{2}\Bigr)\log\frac{e}{1-r}.
\]
Differentiating \eqref{eq:def-fr} gives
\[
f_r'(z) = \frac{2\ell_r(z)}{\log\frac{e}{1-r}}\ell_r'(z)
\quad \Longrightarrow \quad
|f_r'(z)| \le (2 + \pi)|\ell_r'(z)|, \qquad z \in \D.
\]
Substituting this pointwise derivative bound into \eqref{eq:def-Qp-norm} and using $f_r(0) = \bigl(\log\frac{e}{1-r}\bigr)^{-1} \le 1$, we obtain
\[
\|f_r\|_{Q_p} = |f_r(0)| + \sup_{a\in\D}\left(\int_\D |f_r'(z)|^2 g(z,a)^p \,dA(z)\right)^{1/2}
\le 1 + (2+\pi)\bigl(\|\ell_r\|_{Q_p} - 1\bigr) \le C_p,
\]
proving uniform boundedness of $\{f_r\}_{1/2<r<1}$ in $Q_p$. On any compact disk $\{|z| \le R\} \subset \D$, we have $|\ell_r(z)| \le \log\frac{e}{1-R} + \frac{\pi}{2}$ uniformly in $r$, while $\log\frac{e}{1-r} \to \infty$ as $r \to 1$. Therefore, $\sup_{|z|\le R}|f_r(z)| \to 0$. 
\end{proof}

The weighted composition representation of the shifted Hausdorff matrix was introduced in \cite{Bellavita2024PAMS}, and we first establish the precise condition under which this representation agrees with the matrix series on $Q_p$.

\begin{lemma}\label{lem:well-defined}
Let $\mu$ be a finite positive Borel measure on $[0,1)$ and $p > 0$. The matrix $\Gamma_\mu$ in \eqref{eq:def-Hmu} acts from $Q_p$ into $H(\D)$ if and only if
\begin{equation}\label{eq:log-moment}
\int_{[0,1)} \log\frac{e}{1-t}\,d\mu(t) < \infty.
\end{equation}
Equivalently, the integral below converges absolutely for all $f \in Q_p$ and every $z \in \D$. Under \eqref{eq:log-moment}, it is locally uniformly absolutely dominated on $\D$ and coincides with \eqref{eq:def-Hmu}, that is,
\begin{equation}\label{eq:integral-reps}
\Gamma_\mu f(z) = \int_{[0,1)} \frac{f(\phi_t(z))}{1-(1-t)z}\,d\mu(t).
\end{equation}
Moreover, differentiation under the integral sign is valid on $\D$.
\end{lemma}

\begin{proof}
Suppose first that \eqref{eq:log-moment} holds and fix $0<R<1$. For $|z|\leq R$ and $0\leq t<1$, 
\begin{equation*}
|1-(1-t)z|\ge 1-(1-t)|z| \ge 1-(1-t)R \ge 1-R,
\end{equation*}
therefore, 
\begin{equation}\label{eq:dt-phit-bounds}
1-|\phi_t(z)| \ge \frac{(1-t)(1-R)}{1-(1-t)R} \ge (1-t)(1-R).
\end{equation}
\eqref{eq:growth-estimate} gives
\begin{equation}\label{eq:Tt-sup-bound}
\sup_{|z|\leq R}|T_tf(z)|\leq C_{p,R}\|f\|_{Q_p}\log\frac{e}{1-t}.
\end{equation}
The right-hand side is $\mu$-integrable on $[0,1)$. Thus the integral $G(z)=\int_{[0,1)}T_tf(z)\,d\mu(t)$ is locally uniformly absolutely dominated. 
Since $T_tf$ is analytic, differentiating $T_t f(z) = \frac{f(\phi_t(z))}{1-(1-t)z}$ with respect to $z$ and using $\phi_t'(z) = \frac{t(1-t)}{(1-(1-t)z)^2}$, we obtain
\[
(T_t f)'(z) = \frac{1-t}{(1-(1-t)z)^2} f(\phi_t(z)) + \frac{t(1-t)}{(1-(1-t)z)^3} f'(\phi_t(z)).
\]
For $|z| \le R$, \eqref{eq:Tt-sup-bound} and $|1 - (1-t)z| \ge 1 - R$ give
\[
\left|\frac{1-t}{(1-(1-t)z)^2} f(\phi_t(z))\right|
\le \frac{1-t}{1-R}|T_t f(z)|
\le \frac{C_{p,R}}{1-R} \|f\|_{Q_p} \log\frac{e}{1-t}.
\]
For the second term, \eqref{eq:Qp-in-Bloch} gives 
$$
|f'(\phi_t(z))| \le \frac{\|f\|_{\B}}{1 - |\phi_t(z)|^2} \le \frac{C_p \|f\|_{Q_p}}{1 - |\phi_t(z)|},
$$
and combining this with \eqref{eq:dt-phit-bounds} yields
\[
\left|\frac{t(1-t)}{(1-(1-t)z)^3} f'(\phi_t(z))\right|
\le \frac{t(1-t)}{(1-R)^3}\frac{C_p \|f\|_{Q_p}}{1 - |\phi_t(z)|}
\le \frac{t(1-t)}{(1-R)^3}\frac{C_p \|f\|_{Q_p}}{(1-t)(1-R)}
\le \frac{C_p}{(1-R)^4} \|f\|_{Q_p}.
\]
Both dominating functions are $\mu$-integrable on $[0,1)$, since $\mu$ is finite and satisfies \eqref{eq:log-moment}. Differentiation under the integral sign therefore proves $G\in H(\D)$.

For $f(z)=\sum_{k=0}^{\infty}a_kz^k\in Q_p$, the partial-sum estimate for Bloch functions due to Kayumov and Wirths \cite[Corollary D]{KayumovWirths2019} states that
\[
\left|\sum_{k=0}^j a_k\right|\leq C\|f\|_{\B}\log(j+2),\qquad j\geq 0.
\]
Fix $n\geq 0$ and $0\leq t<1$, and set $A_j=\sum_{k=0}^ja_k$. By summation by parts and $\binom{n+k}{k}t^k \to 0$ as $k\to\infty$,
\begin{align*}
\left|\sum_{k=0}^N \binom{n+k}{k}a_kt^k\right|
&\leq |A_N|\binom{n+N}{N}t^N+\sum_{k=0}^{N-1}|A_k|\,\left|\binom{n+k}{k}t^k-\binom{n+k+1}{k+1}t^{k+1}\right|\\
&\leq C\|f\|_{\B}\sum_{k=0}^{\infty}\log(k+2)\left|\binom{n+k}{k}t^k-\binom{n+k+1}{k+1}t^{k+1}\right|.
\end{align*}
In the last inequality we used 
$$
\binom{n+N}{N}t^N\leq\sum_{k=N}^{\infty}\left|\binom{n+k}{k}t^k-\binom{n+k+1}{k+1}t^{k+1}\right|
$$
and the monotonicity of $\log(k+2)$. Pascal's identity gives
\[
\left|\binom{n+k}{k}t^k-\binom{n+k+1}{k+1}t^{k+1}\right|\leq t^{k+1}\binom{n+k}{k+1}+(1-t)\binom{n+k}{k}t^k,
\]
where the first binomial coefficient is zero when $n=0$. Using the binomial series and its derivative, we obtain
\begin{equation*}
\sum_{k=0}^{\infty}\left|\binom{n+k}{k}t^k-\binom{n+k+1}{k+1}t^{k+1}\right|
\leq (1-t)^{-n}-1+(1-t)^{-n} \leq 2(1-t)^{-n},
\end{equation*}
and
\begin{align*}
\sum_{k=0}^{\infty}(k+1)\left|\binom{n+k}{k}t^k-\binom{n+k+1}{k+1}t^{k+1}\right|
&\leq nt(1-t)^{-n-1}+(n+1)t(1-t)^{-n-1}+(1-t)^{-n}\\
&\leq (2n+2)(1-t)^{-n-1}.
\end{align*}
Since $\log t = \log\bigl(1 - (1-t)\bigr) \le -(1-t)$, we have $t^k \le e^{-(1-t)k}$ for all $k \ge 0$. Furthermore, using $k+2 \le 2(k+1)$ and the elementary inequality $(1-t)(k+1) \le e^{(1-t)(k+1)}$, we get
\[
k + 2 \le 2(k+1) = \frac{2}{1-t}\cdot (1-t)(k+1) \le \frac{e}{1-t} e^{(1-t)(k+1)},
\]
and taking logarithms on both sides therefore gives
\begin{equation}\label{eq:log(k+2)}
\log(k+2) \le \log\frac{e}{1-t} + (1-t)(k+1), \qquad k \ge 0.
\end{equation}
Using the preceding estimates, together with \eqref{eq:Qp-in-Bloch} and \eqref{eq:log(k+2)}, we obtain
\begin{align}\label{eq:bound}
\left|(1-t)^n\sum_{k=0}^N\binom{n+k}{k}a_kt^k\right|&\leq C\|f\|_{\B}(1-t)^{n}\sum_{k=0}^{\infty}\log(k+2)\left|\binom{n+k}{k}t^k-\binom{n+k+1}{k+1}t^{k+1}\right|\nonumber \\
&\leq C\|f\|_{\B}(1-t)^{n}\log\frac{e}{1-t}\sum_{k=0}^{\infty}\left|\binom{n+k}{k}t^k-\binom{n+k+1}{k+1}t^{k+1}\right|\nonumber \\
&+C\|f\|_{\B}(1-t)^{n+1}\sum_{k=0}^{\infty}(k+1)\left|\binom{n+k}{k}t^k-\binom{n+k+1}{k+1}t^{k+1}\right|\nonumber \\
&\leq 2C\|f\|_{\B}\log\frac{e}{1-t}+C(2n+2)\|f\|_{\B}\nonumber \\
&\leq C_{n,p}\|f\|_{Q_p}\log\frac{e}{1-t}.
\end{align}
The bound is uniform in $N$ and is $\mu$-integrable by \eqref{eq:log-moment}.

For each fixed $t \in [0,1)$ and $|z| < 1$, we have $|\phi_t(z)| < 1$ and $|(1-t)z| < 1$. Expanding $f(\phi_t(z)) = \sum_{k=0}^\infty a_k \phi_t(z)^k$ and then $(1-(1-t)z)^{-k-1} = \sum_{n=0}^\infty \binom{n+k}{k}(1-t)^n z^n$, we obtain
\begin{align*}
T_t f(z)
&= \frac{1}{1-(1-t)z}\sum_{k=0}^\infty a_k \left(\frac{t}{1-(1-t)z}\right)^k
= \sum_{k=0}^\infty a_k t^k \bigl(1 - (1-t)z\bigr)^{-k-1} \\
&= \sum_{k=0}^\infty a_k t^k \sum_{n=0}^\infty \binom{n+k}{k} (1-t)^n z^n
= \sum_{n=0}^\infty \left[(1-t)^n \sum_{k=0}^\infty \binom{n+k}{k} a_k t^k\right] z^n,
\end{align*}
The interchange of sums in the last step is justified by absolute convergence. Indeed,
\[
\sum_{k=0}^{\infty}\sum_{n=0}^{\infty}|a_k|\binom{n+k}{k}t^k(1-t)^n|z|^n
=\frac{1}{1-(1-t)|z|}\sum_{k=0}^{\infty}|a_k|\left(\frac{t}{1-(1-t)|z|}\right)^k<\infty.
\]
Thus the $n$-th Taylor coefficient $[z^n] T_t f(z)$ of $T_t f$ at $z = 0$ is
\begin{equation}\label{eq:zn-coeff-Tt}
[z^n] T_t f(z) = (1-t)^n \sum_{k=0}^\infty \binom{n+k}{k} a_k t^k = \lim_{N\to\infty} (1-t)^n \sum_{k=0}^N \binom{n+k}{k} a_k t^k,
\end{equation}
which also holds trivially at $t = 0$, since both sides equal $a_0$. By \eqref{eq:bound}, for fixed $n \ge 0$ the partial sums on the right-hand side of \eqref{eq:zn-coeff-Tt} are dominated uniformly in $N \ge 0$ by $C_{n,p} \|f\|_{Q_p}\log\frac{e}{1-t}$, which is $\mu$-integrable by \eqref{eq:log-moment}. Applying Lebesgue's dominated convergence theorem gives
\begin{equation*}
\lim_{N\to\infty}\sum_{k=0}^N\gamma_{n,k}a_k =\lim_{N\to\infty}\int_{[0,1)}(1-t)^n\sum_{k=0}^N\binom{n+k}{k}a_kt^k\,d\mu(t)=\int_{[0,1)}[z^n]T_tf(z)\,d\mu(t).
\end{equation*}
By the Cauchy integral formula and Fubini's theorem, justified by the local uniform absolute domination above,
\begin{align*}
[z^n]G(z)
&=\frac{1}{2\pi i}\int_{|z|=R}\frac{1}{z^{n+1}}\left(\int_{[0,1)}T_tf(z)\,d\mu(t)\right)dz\\
&=\int_{[0,1)}\left(\frac{1}{2\pi i}\int_{|z|=R}\frac{T_tf(z)}{z^{n+1}}\,dz\right)d\mu(t)\\
&=\int_{[0,1)}[z^n]T_tf(z)\,d\mu(t).
\end{align*}
Consequently, every row of \eqref{eq:def-Hmu} converges in the ordinary sense to $[z^n]G(z)$. Since $G$ is analytic on $\D$, its Taylor series converges locally uniformly to $G$, which proves \eqref{eq:integral-reps}.

Conversely, the function $\ell(z)=\log\frac{e}{1-z}=1+\sum_{k=1}^{\infty}\frac{z^k}{k}$ belongs to $Q_p$ by Lemma~\ref{lem:test-functions}. As $\gamma_{0,k}=\int_{[0,1)}t^k\,d\mu(t)\geq 0$, Fubini's theorem gives
\begin{equation*}
\gamma_{0,0}+\sum_{k=1}^{\infty}\frac{\gamma_{0,k}}{k}=\int_{[0,1)}\left(1+\sum_{k=1}^{\infty}\frac{t^k}{k}\right)d\mu(t)=\int_{[0,1)}\log\frac{e}{1-t}\,d\mu(t).
\end{equation*}
Thus ordinary convergence of the zeroth row of $\Gamma_\mu\ell$ implies \eqref{eq:log-moment}. Similarly, absolute convergence of the integral for every $f\in Q_p$ and $z\in\D$ implies \eqref{eq:log-moment} upon taking $f=\ell$ and $z=0$.
\end{proof}

\begin{lemma}\label{lem:local-null}
Suppose $\sup_{j\ge 1}\|f_j\|_{Q_p} < \infty$ and $f_j \to 0$ locally uniformly on $\D$. If \eqref{eq:log-moment} holds, then $\Gamma_\mu f_j \to 0$ locally uniformly on $\D$.
\end{lemma}

\begin{proof}
Fix $0 < R < 1$ and set $M = \sup_{j\ge 1}\|f_j\|_{Q_p} < \infty$. For $|z|\le R$ and $0\le t<1$, For $|z| \le R$ and $0 \le t < 1$, we have
\[
|1 - (1-t)z| \ge 1 - (1-t)|z| \ge 1 - (1-t)R \ge 1 - R > 0.
\]
Therefore,
\[
|\phi_t(z)| = \frac{t}{|1 - (1-t)z|} \le \frac{t}{1 - (1-t)R},
\]
and 
\begin{equation}\label{eq:dt-phit-bounds-local}
1 - |\phi_t(z)|
\ge 1 - \frac{t}{1 - (1-t)R}
= \frac{(1-t)(1-R)}{1 - (1-t)R}
\ge (1-t)(1-R).
\end{equation}
The same bounds hold at $t = 0$. Applying the growth estimate \eqref{eq:growth-estimate} to $f(\phi_t(z))$ and using \eqref{eq:dt-phit-bounds-local} gives, for all $|z| \le R$ and $0 \le t < 1$,
\begin{align}\label{eq:Tt-sup-bound-local}
\sup_{|z|\le R} |T_t f(z)|
&= \sup_{|z|\le R} \frac{|f(\phi_t(z))|}{|1 - (1-t)z|}\nonumber \\
&\le \frac{C_p \|f\|_{Q_p}}{1 - R} \sup_{|z|\le R} \log\frac{e}{1 - |\phi_t(z)|} \nonumber \\
&\le \frac{C_p \|f\|_{Q_p}}{1 - R} \log\frac{e}{(1-t)(1-R)}\nonumber \\
&= \frac{C_p \|f\|_{Q_p}}{1 - R}\left(\log\frac{e}{1-t} + \log\frac{1}{1-R}\right) \nonumber \\
&\le C_{p,R} \|f\|_{Q_p} \log\frac{e}{1-t}. 
\end{align}
By \eqref{eq:Tt-sup-bound-local},
\[
\sup_{|z|\le R} |T_t f_j(z)| \le C_{p,R} M \log\frac{e}{1-t}, \qquad j \ge 1,\; 0 \le t < 1.
\]
For each fixed $t \in [0,1)$, the estimate $|\phi_t(z)| \le \frac{t}{1-(1-t)R} < 1$ shows that $\phi_t(\{|z| \le R\})$ is contained in a compact subset of $\D$, which implies that $\lim_{j\to\infty}\sup_{|z|\le R}|T_t f_j(z)| = 0$. Since $t \mapsto C_{p,R} M \log\frac{e}{1-t}$ is $\mu$-integrable by \eqref{eq:log-moment}, Lebesgue's dominated convergence theorem gives
\[
\limsup_{j\to\infty} \sup_{|z|\le R} |\Gamma_\mu f_j(z)|
\le \limsup_{j\to\infty} \int_{[0,1)} \sup_{|z|\le R} |T_t f_j(z)|\,d\mu(t)
= \int_{[0,1)} \lim_{j\to\infty} \sup_{|z|\le R} |T_t f_j(z)|\,d\mu(t) = 0. \qedhere
\]
\end{proof}

\begin{lemma}\label{lem:Gamma-comp-contract}
Let $\psi:\D\to\D$ be a univalent holomorphic self-map. Then
\[
\|f\circ\psi\|_{Q_p,*}\le \|f\|_{Q_p,*},
\qquad f\in Q_p.
\]
\end{lemma}

\begin{proof}
By the Schwarz--Pick lemma,
\[
|\varphi_{\psi(a)}(\psi(z))|\le |\varphi_a(z)|,
\]
and hence $g(z,a)\le g(\psi(z),\psi(a))$. Since $\psi$ is univalent, the change of variables $w=\psi(z)$ gives
\begin{align*}
\int_\D |(f\circ\psi)'(z)|^2g(z,a)^p\,dA(z)
&\le
\int_\D |f'(\psi(z))|^2|\psi'(z)|^2
g(\psi(z),\psi(a))^p\,dA(z)\\
&=
\int_{\psi(\D)}|f'(w)|^2g(w,\psi(a))^p\,dA(w)\\
&\le \|f\|_{Q_p,*}^2.
\end{align*}
Taking the supremum over $a\in\D$ proves the assertion.
\end{proof}

\begin{lemma}\label{lem:Gamma-R-compact}
For $0<t<1$, define
\[
(R_tf)(z):=\frac{\phi_t(z)-1}{t}f(\phi_t(z)).
\]
Let $0<\delta<1/2$ and let $\nu$ be a finite positive Borel measure supported on $[\delta,1-\delta]$. Then
\begin{enumerate}
\item[(i)] There is a constant $M_p>0$ such that
\[
\sup_{b\in\D}
\int_\D
\left(1+\log\frac{2}{1-|w|}\right)^2g(w,b)^pdA(w)
\le M_p,
\]
and
\[
\lim_{|b|\to1^-}
\int_\D
\left(1+\log\frac{2}{1-|w|}\right)^2g(w,b)^pdA(w)=0.
\]
\item[(ii)] There is a constant $C_p>0$ such that
\[
\|R_tf\|_{Q_p,*}\le \frac{C_p}{t}\|f\|_{Q_p},
\qquad f\in Q_p.
\]
\item[(iii)] The operator
\[
R_\nu f:=\int_{[\delta,1-\delta]}R_tfd\nu(t)
\]
is compact on $Q_p$.
\end{enumerate}
\end{lemma}

\begin{proof}
(i) By the Cauchy--Schwarz inequality,
\begin{align*}
 &\int_\D \left(1+\log\frac{2}{1-|w|}\right)^2 g(w,b)^pdA(w)\\
 \le&
 \left(\int_\D\left(1+\log\frac{2}{1-|w|}\right)^4 dA(w)\right)^{1/2}
 \left(\int_\D g(w,b)^{2p}\,dA(w)\right)^{1/2}.
\end{align*}
The first factor is finite by polar integration. To evaluate the second factor, we apply the change of variables $w=\varphi_b(u)$, which gives $g(w,b)=\log(1/|u|)$ and
$dA(w)=(1-|b|^2)^2|1-\bar b u|^{-4}dA(u)$. Expanding $(1-\bar b u)^{-2}$ in powers of $u$ and applying Parseval's identity, we obtain
\[
\begin{aligned}
 \int_\D g(w,b)^{2p}\,dA(w)
 &=2(1-|b|^2)^2\sum_{n=1}^{\infty}n^2 |b|^{2(n-1)}
    \int_0^1 r^{2n-1}\left(\log\frac{1}{r}\right)^{2p}dr\\
 &=\frac{\Gamma(2p+1)}{2^{2p}}(1-|b|^2)^2
   \sum_{n=1}^{\infty}n^{1-2p}|b|^{2(n-1)} .
\end{aligned}
\]
The radial sum and integral may be interchanged by Fubini's theorem.
The last equality follows from the gamma integral after the substitution $r\mapsto-2n\log r$.
Since
\[
 (1-|b|^2)^2\sum_{n=1}^{\infty} n |b|^{2(n-1)}=1,
\]
we have 
\begin{equation*}
\int_\D g(w,b)^{2p}\,dA(w)\le\Gamma(2p+1)/2^{2p}
\end{equation*}
for every $b$. To obtain the limit, split the series with $n^{1-2p}$ at $N$. After multiplication by $(1-|b|^2)^2$, the first $N$ terms tend to zero as $|b|\to1$,
and the remaining terms sum to at most $(N+1)^{-2p}$, since
$n^{-2p}\le (N+1)^{-2p}$ for $n>N$. Letting $|b|\to1$ and then
$N\to\infty$ gives 
\begin{equation*}
\int_\D g(w,b)^{2p}\,dA(w)\to0.
\end{equation*}
The Cauchy--Schwarz bound above proves both assertions.

(ii) Differentiating $R_tf$ gives
\begin{equation}\label{eq:Gamma-R-deriv}
(R_tf)'(z)
=
\frac{1-t}{(1-(1-t)z)^2}f(\phi_t(z))
+
\frac{\phi_t(z)-1}{t}f'(\phi_t(z))\phi_t'(z).
\end{equation}
Since $|\phi_t(z)-1|\le2$ on $\D$, Lemma~\ref{lem:Gamma-comp-contract} yields
\[
 \sup_{a\in\D}\left(\int_\D
 \left|\frac{\phi_t(z)-1}{t}(f\circ\phi_t)'(z)\right|^2
 g(z,a)^p\,dA(z)\right)^{1/2}
 \le \frac{2}{t}\|f\circ\phi_t\|_{Q_p,*}
 \le \frac{2}{t}\|f\|_{Q_p,*}.
\]
For the first term, note that
\[
\frac{1-t}{(1-(1-t)z)^2}=\frac{\phi_t'(z)}{t}.
\]
Using $g(z,a)\le g(\phi_t(z),\phi_t(a))$ and changing variables $w=\phi_t(z)$, we obtain
\begin{equation}\label{eq:Gamma-R-first-cov}
\int_\D \left|\frac{1-t}{(1-(1-t)z)^2}f(\phi_t(z))\right|^2
g(z,a)^p\,dA(z)\le \frac{1}{t^2}\int_\D |f(w)|^2g(w,\phi_t(a))^p\,dA(w).
\end{equation}
By~\eqref{eq:growth-estimate},
\[
|f(w)|\lesssim
\|f\|_{Q_p}\left(1+\log\frac{2}{1-|w|}\right).
\]
Part (i) therefore bounds the right-hand side of~\eqref{eq:Gamma-R-first-cov} by
$C_p^2t^{-2}\|f\|_{Q_p}^2$. This proves (ii).

(iii) Let $\{f_n\}$ be bounded in $Q_p$ and converge locally uniformly to zero on $\D$. We show that
\[
\|R_\nu f_n\|_{Q_p}\longrightarrow0.
\]
Fix $t\in[\delta,1-\delta]$. For the first term in~\eqref{eq:Gamma-R-deriv}, if
$|\phi_t(a)|$ is sufficiently close to $1$, part (i) and~\eqref{eq:Gamma-R-first-cov}
make its $Q_p$ seminorm arbitrarily small, uniformly in $a$. If
$|\phi_t(a)|\le r_0<1$, split the integral in~\eqref{eq:Gamma-R-first-cov}
into $|w|\le\rho$ and $|w|>\rho$. On the first set, $f_n\to0$ uniformly.
On the second set, $g(w,\phi_t(a))\lesssim 1-|w|$, and
\[
\int_{|w|>\rho}
\left(1+\log\frac{2}{1-|w|}\right)^2
(1-|w|)^p\,dA(w)\longrightarrow0
\]
as $\rho\to1$. Thus the first term in~\eqref{eq:Gamma-R-deriv}
tends to zero in the $Q_p$ seminorm.

For the second term, fix $\eta>0$ and put
\[
E_\eta:=\{z\in\D:|\phi_t(z)-1|<\eta\}.
\]
For $E_\eta$, its squared integral is at most
\[
\frac{\eta^2}{t^2}
\|f_n\circ\phi_t\|_{Q_p,*}^2
\le \frac{\eta^2}{t^2}\|f_n\|_{Q_p,*}^2.
\]
For $\D\setminus E_\eta$, the set $\phi_t(\D\setminus E_\eta)$ is contained
in a compact subdisk of $\D$. Consequently, $f_n'\circ\phi_t\to0$ uniformly there,
while
\[
\sup_{a\in\D}\int_\D|\phi_t'(z)|^2g(z,a)^p\,dA(z)
=\|\phi_t\|_{Q_p,*}^2<\infty.
\]
Taking the limits $n\to\infty$ and then $\eta\to0$ proves
$\|R_tf_n\|_{Q_p,*}\to0$. Furthermore,
\[
(R_tf_n)(0)=\frac{t-1}{t}f_n(t)\longrightarrow0.
\]
By part (ii) and the growth estimate, $\|R_tf_n\|_{Q_p}$ is uniformly
bounded for $t\in[\delta,1-\delta]$. Minkowski's inequality and the dominated
convergence then yield
\[
\|R_\nu f_n\|_{Q_p}
\le\int_{[\delta,1-\delta]}\|R_tf_n\|_{Q_p}\,d\nu(t)
\longrightarrow0.
\]
Every bounded sequence in $Q_p$ has a locally uniformly convergent
subsequence. Applying the preceding argument to the difference between
this subsequence and its locally uniform limit proves that $R_\nu$ is compact.
\end{proof}

\begin{lemma}\label{lem:Gamma-L-exact}
For every $p>0$, the function $L(z)=\log\frac{1+z}{1-z}$ satisfies
\begin{equation}\label{eq:Gamma-L-Qp-exact}
\|L\|_{Q_p,*}^2
=
\frac{\Gamma(p+1)}{2^{p-2}}
\left(1-2^{-(p+1)}\right)\zeta(p+1),
\end{equation}
where $\zeta(p+1)=\sum_{n=1}^\infty1/n^{p+1}$.
\end{lemma}

\begin{proof}
If $h(w)=\sum_{n=1}^\infty c_nw^n$, polar integration and Parseval's
identity give
\begin{equation}\label{eq:Gamma-Qp-Parseval}
\int_\D |h'(w)|^2
\left(\log\frac1{|w|}\right)^p\,dA(w)
=
\frac{\Gamma(p+1)}{2^p}
\sum_{n=1}^\infty\frac{|c_n|^2}{n^{p-1}}.
\end{equation}
For a fixed $a\in\D$, set
\[
u_1=\frac{1+\bar a}{1+a},
\qquad
u_2=-\frac{1-\bar a}{1-a}.
\]
Both numbers have modulus one, and
\[
\frac{1+\varphi_a(w)}{1-\varphi_a(w)}
=
\frac{1+a}{1-a}\frac{1-u_1w}{1-u_2w}.
\]
It follows that
\[
(L\circ\varphi_a)'(w)
=
\frac{u_2}{1-u_2w}-\frac{u_1}{1-u_1w}
=
\sum_{n=0}^\infty(u_2^{n+1}-u_1^{n+1})w^n.
\]
Let $u_1\bar u_2=e^{i\theta}$. By~\eqref{eq:Gamma-Qp-Parseval},
\[
\int_\D |(L\circ\varphi_a)'(w)|^2
\left(\log\frac1{|w|}\right)^p\,dA(w)
=
\frac{2\Gamma(p+1)}{2^p}
\sum_{n=1}^\infty\frac{1-\cos(n\theta)}{n^{p+1}}.
\]
Using
\[
\frac1{n^{p+1}}
=\frac1{\Gamma(p+1)}\int_0^\infty s^pe^{-ns}\,ds
\]
and summing the geometric series, we get
\[
\sum_{n=1}^\infty\frac{1-\cos(n\theta)}{n^{p+1}}
=
\frac1{\Gamma(p+1)}
\int_0^\infty s^p
\left(
\frac1{e^s-1}
-\frac{e^s\cos\theta-1}{e^{2s}-2e^s\cos\theta+1}
\right)ds.
\]
For every $s>0$, the function
\[
x\longmapsto
\frac{e^sx-1}{e^{2s}-2e^sx+1}
\]
is increasing on $[-1,1]$. Hence the last integral is maximal when
$\cos\theta=-1$. This value is attained at $a=0$. Therefore
\[
\|L\|_{Q_p,*}^2
=
\frac{\Gamma(p+1)}{2^p}
\sum_{n=1}^\infty\frac{|(-1)^n-1|^2}{n^{p+1}},
\]
which is exactly~\eqref{eq:Gamma-L-Qp-exact}.
\end{proof}

\begin{lemma}\label{lem:Gamma-test-weak-null}
Let $(\varepsilon_j)$ be a decreasing sequence in $(0,1/4)$ with $\varepsilon_j\to0$. For $0<\varepsilon<1/4$, put
\[
r_1=1-\varepsilon,\qquad r_2=1-\sqrt{\varepsilon},
\qquad
h_\varepsilon(z)=\log\frac{1-r_2z}{1-r_1z}.
\]
Then
\[
\|h_\varepsilon\|_{Q_p}\le \|L\|_{Q_p,*},
\]
and $h_{\varepsilon_j}\rightharpoonup0$ weakly in $Q_p$. Consequently,
\[
\|Kh_{\varepsilon_j}\|_{Q_p}\longrightarrow0
\]
for every compact operator $K:Q_p\to Q_p$.
\end{lemma}

\begin{proof}
Define
\[
\sigma_\varepsilon(z)
=
\frac{(r_1-r_2)z}{2-(r_1+r_2)z}.
\]
Since $r_1-r_2<2-r_1-r_2$, the map $\sigma_\varepsilon$ is a univalent
self-map of $\D$. A direct calculation gives
\[
h_\varepsilon=L\circ\sigma_\varepsilon.
\]
Noting that $h_\varepsilon(0)=0$, Lemma~\ref{lem:Gamma-comp-contract} then gives
\[
\|h_\varepsilon\|_{Q_p}
=\|h_\varepsilon\|_{Q_p,*}
\le\|L\|_{Q_p,*}.
\]
For a fixed $a\in\D$, put
\[
\alpha_j(a)=\frac{r_j-\bar a}{1-r_ja},
\qquad j=1,2.
\]
A direct calculation gives
\[
(h_\varepsilon\circ\varphi_a)'(w)
=
\frac{\alpha_2(a)}{1+\alpha_2(a)w}
-\frac{\alpha_1(a)}{1+\alpha_1(a)w}
=
\sum_{n=0}^\infty
(-1)^n\bigl(\alpha_2(a)^{n+1}-\alpha_1(a)^{n+1}\bigr)w^n.
\]
As $\varepsilon\to0$, both $\alpha_1(a)$ and $\alpha_2(a)$ tend to
$(1-\bar a)/(1-a)$, while their moduli are less than one. By
\eqref{eq:Gamma-Qp-Parseval} and dominated convergence for series,
\[
\|(h_\varepsilon\circ\varphi_a)'\|_
{L^2(\D,(\log\frac1{|w|})^p\,dA(w))}
\longrightarrow0
\qquad(a\in\D).
\]

We now prove weak convergence. Let $Y$ be the closed linear span in $Q_p$
of $\{h_{\varepsilon_j}:j\ge1\}$. On finite linear combinations of these
functions, define
\[
(\Phi f)(a):=(f\circ\varphi_a)' \in
L^2\left(\D,\left(\log\frac1{|w|}\right)^p dA(w)\right).
\]
Each such finite linear combination is holomorphic in a neighborhood of
$\overline{\D}$. Part (i) of Lemma~\ref{lem:Gamma-R-compact} therefore
shows that $\Phi f$ vanishes at the boundary of $\D$. The map is continuous in $a$. The change of variables
$z=\varphi_a(w)$ gives
\[
\|(\Phi f)(a)\|_{L^2\left(\D,\left(\log\frac1{|w|}\right)^p dA(w)\right)}^2
=\int_\D |f'(z)|^2g(z,a)^p\,dA(z),
\]
therefore
\[
\sup_{a\in\D}\|(\Phi f)(a)\|_{L^2\left(\D,\left(\log\frac1{|w|}\right)^p dA(w)\right)}=\|f\|_{Q_p,*}=\|f\|_{Q_p}
\]
on the subspace of functions vanishing at the origin. Thus $\Phi$ extends to an isometric
embedding of $Y$ into $C_0\left(\D,L^2\left(\D,\left(\log\frac1{|w|}\right)^p dA(w)\right)\right)$.

By the Hahn--Banach theorem, every bounded linear functional
on \(Y\) can be extended to $C_0\left(\D,L^2\left(\D,\left(\log\frac1{|w|}\right)^p dA(w)\right)\right)$. Then, by the vector-valued Riesz representation theorem (see~\cite{DU1977}),
there exists an $L^2\left(\D,\left(\log\frac1{|w|}\right)^p dA(w)\right)^*$-valued measure $m$ of finite
total variation on $\mathbb D$ such that
\[
\Lambda(f)=
\int_{\mathbb D}
\langle (\Phi f)(a),dm(a)\rangle,
\qquad f\in Y.
\]
Consequently,
\[
\begin{aligned}
|\Lambda(h_{\varepsilon_j})|
&\leq
\int_{\mathbb D}
\|(\Phi h_{\varepsilon_j})(a)\|_{L^2\left(\D,\left(\log\frac1{|w|}\right)^p dA(w)\right)}
\,d|m|(a).
\end{aligned}
\]
For every fixed $a\in\mathbb D$, the pointwise
convergence established above gives
\[
\|(\Phi h_{\varepsilon_j})(a)\|_{L^2\left(\D,\left(\log\frac1{|w|}\right)^p dA(w)\right)}
\longrightarrow 0.
\]
Moreover, by the isometric property of $\Phi$ and
the uniform boundedness of the test functions,
\[
\|(\Phi h_{\varepsilon_j})(a)\|_{L^2\left(\D,\left(\log\frac1{|w|}\right)^p dA(w)\right)}
\leq
\|h_{\varepsilon_j}\|_{Q_p}
\leq \|L\|_{Q_p,*}.
\]
Since $m$ has finite total variation, the dominated
convergence theorem yields
\[
\lim_{j\to\infty}
\Lambda(h_{\varepsilon_j})=0.
\]
Since $\Lambda\in Y^*$ is arbitrary, we obtain
\[
h_{\varepsilon_j}\rightharpoonup 0
\quad\text{in }Y,
\]
and hence also in $Q_p$, since $Y$ is a closed
subspace of $Q_p$.

Thus, for any compact operator $K:Q_p\to Q_p$, we have
\[
\lim_{j\to\infty}
\|Kh_{\varepsilon_j}\|_{Q_p}=0.
\]
This completes the proof.
\end{proof}

For every $f\in\B$ and $z\in\D$, we have
\begin{equation}\label{eq:bloch-pointwise}
|f(z)|\le |f(0)|+\|f\|_{\B,*}\int_0^{|z|}\frac{ds}{1-s^2}
=|f(0)|+\|f\|_{\B,*}A(|z|).
\end{equation}

\begin{lemma}\label{lem:strip-bloch}
Suppose $g\in H(\D)$ satisfies $|\operatorname{Im}g(z)|<\frac{\pi}{4}$ for all $z\in\D$, then $\|g\|_{\B,*}\le 1$. In particular, for $0\le a<b\le1$, the function
\[
u_{a,b}(z):=A(bz)-A(az)
=\frac12\log\frac{1+bz}{1-bz}
-\frac12\log\frac{1+az}{1-az}
\]
satisfies $u_{a,b}(0)=0$ and $\|u_{a,b}\|_{\B}\le1$.
\end{lemma}

\begin{proof}
For $w=u+iv\in\C$ with $|v|<\frac{\pi}{4}$, we have
$\operatorname{Re}(e^{2w})=e^{2u}\cos(2v)>0$, and thus
$\tanh w=\frac{e^{2w}-1}{e^{2w}+1}\in\D$. A direct calculation gives
\[
|\cosh w|^2-|\sinh w|^2=\cos(2v),
\qquad
1-|\tanh w|^2=\cos(2v)|\sech^2w|.
\]
Applying the Schwarz--Pick lemma to $h=\tanh\circ g:\D\to\D$, we obtain
\[
(1-|z|^2)|g'(z)||\sech^2g(z)|
=(1-|z|^2)|h'(z)|
\le1-|h(z)|^2
=\cos(2\operatorname{Im}g(z))|\sech^2g(z)|.
\]
Hence $\|g\|_{\B,*}\le1$.

For $z=re^{i\theta}\in\D$,
\[
\operatorname{Im}A(re^{i\theta})
=\frac12\arctan\frac{2r\sin\theta}{1-r^2}.
\]
When $\sin\theta\ge0$, the function
$r\mapsto\frac{2r\sin\theta}{1-r^2}$ is nondecreasing. Thus
\[
0\le\operatorname{Im}A(az)
\le\operatorname{Im}A(bz)<\frac{\pi}{4},
\]
and consequently
$0\le\operatorname{Im}u_{a,b}(z)<\frac{\pi}{4}$. When $\sin\theta<0$, we have $\sin(-\theta)>0$. Since $\overline{z}=re^{-i\theta}$ and
$u_{a,b}(\overline{z})=\overline{u_{a,b}(z)}$,
it follows that
\[
0\leq \operatorname{Im}u_{a,b}(\overline{z})
=-\operatorname{Im}u_{a,b}(z)<\frac{\pi}{4}.
\]
Thus
\[
-\frac{\pi}{4}<\operatorname{Im}u_{a,b}(z)\leq 0.
\]
Combining the two cases, we obtain
\[
|\operatorname{Im}u_{a,b}(z)|<\frac{\pi}{4},
\qquad z\in\mathbb D.
\]
The first part of the lemma now yields $\|u_{a,b}\|_{\B,*}\le1$.
\end{proof}

\begin{lemma}\label{lem:compact-null-seq}
Let $\{u_k\}\subset\B$ be a bounded sequence such that $u_k(0)=0$, each $u_k$ is holomorphic in a neighborhood of $\overline{\D}$ and $u_k\to0$ locally uniformly on $\D$. Then
\[
\|Ku_k\|_{\B}\longrightarrow0
\]
for every compact operator $K:\B\to\B$.
\end{lemma}

The following two identities explain how multiplication by $z$ and
composition with a univalent map act on the Dirichlet integral.

\begin{lemma}\label{lem:shift}
For every $f\in\Dir$, the function $F(z)=zf(z)$ belongs to $\Dir$ and satisfies
\begin{equation}\label{eq:shift-id}
 \Dir(zf)=\|f\|_{\Dir}^2.
\end{equation}
\end{lemma}

\begin{proof}
Let $f \in \Dir$ have 
\[
  f(z) = \sum_{k=0}^{\infty} a_k z^k, \qquad z \in \D.
\]
Recall from \eqref{eq:Dir-int} that for  $g(z) = \sum_{m=0}^{\infty} b_m z^m$ on $\D$  gives
\[
  \Dir(g) = \int_{\D} |g'(z)|^2\,dA(z) = \sum_{m=1}^{\infty} m\,|b_m|^2,
\]
and by \eqref{eq:Dir-norm}, we have
\[
  \|g\|_{\Dir}^2 = \|g\|_{H^2}^2 + \Dir(g) = \sum_{m=0}^{\infty} |b_m|^2 + \sum_{m=1}^{\infty} m\,|b_m|^2 = \sum_{m=0}^{\infty} (m+1)\,|b_m|^2.
\]
In particular, since $f \in \Dir$, we have $\|f\|_{\Dir}^2 = \sum_{k=0}^{\infty} (k+1)\,|a_k|^2 < \infty$.

Now  $F(z) = zf(z)$  is analytic on $\D$  with 
\[
  F(z) = zf(z) = \sum_{k=0}^{\infty} a_k z^{k+1} = \sum_{m=1}^{\infty} a_{m-1} z^m.
\]
Writing $F(z) = \sum_{m=0}^{\infty} b_m z^m$, we see that $b_0 = 0$ and $b_m = a_{m-1}$ for all $m \ge 1$. Applying \eqref{eq:Dir-int} to $F = zf$ , we obtain
\[
  \Dir(zf)
  = \sum_{m=1}^{\infty} m\,|b_m|^2
  = \sum_{m=1}^{\infty} m\,|a_{m-1}|^2
  = \sum_{k=0}^{\infty} (k+1)\,|a_k|^2.
\]
By \eqref{eq:Dir-norm} , we get
\[
  \Dir(zf) = \sum_{k=0}^{\infty} (k+1)\,|a_k|^2 = \|f\|_{\Dir}^2 < \infty,
\]
which shows that $F(z) = zf(z) \in \Dir$ and establishes \eqref{eq:shift-id}.
\end{proof}

\begin{lemma}\label{lem:univalent}
Let $\psi:\D\to\D$ be a univalent analytic map. Then
\begin{equation*}
 \Dir(f\circ\psi)=\int_{\psi(\D)}|f'(w)|^2\,dA(w)\le\Dir(f), \qquad f\in\Dir.
\end{equation*}
\end{lemma}

\begin{proof}
Let $f \in \Dir$. Since $\psi(\D) \subseteq \D$ and both $f$ and $\psi$ are analytic on $\D$ ,then we get
\[
  \Dir(f \circ \psi)
  = \int_{\D} |(f \circ \psi)'(z)|^2\,dA(z)
  = \int_{\D} |f'(\psi(z))|^2 |\psi'(z)|^2\,dA(z).
\]
Since $\psi:\D \to \D$ is univalent, the Open Mapping Theorem implies that $\psi(\D)$ is an open subset of $\D$, and $\psi'(z) \neq 0$ for all $z \in \D$. Let $z = x + iy$ and $w = \psi(z) = u(x,y) + i v(x,y)$, the C-R equations show that 
\[
  \det \begin{pmatrix} u_x & u_y \\ v_x & v_y \end{pmatrix}
  = u_x v_y - u_y v_x
  = u_x^2 + v_x^2
  = |\psi'(z)|^2 > 0.
\]
Put $w = \psi(z)$ ,then $$dA(w) = |\psi'(z)|^2\,dA(z).$$ 
Therefore,
\[
  \Dir(f \circ \psi)
  = \int_{\D} |f'(\psi(z))|^2 |\psi'(z)|^2\,dA(z)
  = \int_{\psi(\D)} |f'(w)|^2\,dA(w)
  \le \int_{\D} |f'(w)|^2\,dA(w)
  = \Dir(f).
\]
as claimed.
\end{proof}

Next, we find the exact condition under which the matrix $\Gamma_\mu$ in \eqref{eq:def-Hmu} maps $\Dir$ into $H(\D)$ and admits the integral representation
\begin{equation}\label{eq:int-rep}
 \Gamma_\mu f(z)=\int_{[0,1)}\frac{f(\phi_t(z))}{1-(1-t)z}\,d\mu(t), \qquad z\in\D.
\end{equation}

\begin{lemma}\label{lem:int-rep}
Let $\mu$ be a finite positive Borel measure on $[0,1)$. The matrix $\Gamma_\mu$ in \eqref{eq:def-Hmu} maps $\Dir$ into $H(\D)$ if and only if
\begin{equation}\label{eq:energy-cond}
 \int_{[0,1)}\int_{[0,1)}\log\frac{e}{1-st}\,d\mu(s)\,d\mu(t)<\infty,
\end{equation}
or equivalently $\mathcal{E}(\mu)<\infty$. Under \eqref{eq:energy-cond}, the integral in \eqref{eq:int-rep} is locally uniformly absolutely dominated on $\D$ for every $f\in\Dir$, agrees with \eqref{eq:def-Hmu}, and allows differentiation under the integral sign on $\D$. Furthermore,
\begin{equation}\label{eq:origin-norm}
 \sup_{\|f\|_{\Dir}\le 1}|(\Gamma_\mu f)(0)|=\mathcal{E}(\mu)^{1/2}.
\end{equation}
\end{lemma}

\begin{proof}
We first show that $k_s(t)\asymp\log\frac{e}{1-st}$ for all $s,t\in[0,1)$.
Indeed, since
\[
\frac{1}{2k}\leq\frac{1}{k+1}\leq\frac{1}{k},
\qquad k\geq1,
\]
we have
\[
\begin{aligned}
\frac12\log\frac{e}{1-st}
&\leq 1+\frac12\sum_{k=1}^{\infty}\frac{(st)^k}{k}\\
&\leq 1+\sum_{k=1}^{\infty}\frac{(st)^k}{k+1}\\
&=k_s(t)\\
&\leq 1+\sum_{k=1}^{\infty}\frac{(st)^k}{k}\\
&=\log\frac{e}{1-st}.
\end{aligned}
\]
Consequently, we obtain
\begin{equation*}
\mathcal E(\mu)=\int_{[0,1)}\int_{[0,1)}
k_s(t)\,d\mu(s)\,d\mu(t)\asymp\int_{[0,1)}\int_{[0,1)}
\log\frac{e}{1-st}d\mu(s)d\mu(t).
\end{equation*}
It follows that \eqref{eq:energy-cond} is equivalent to $\mathcal E(\mu)<\infty$.

Suppose first that $\Gamma_\mu$ maps $\Dir$ into $H(\D)$. Then for every $f(z)=\sum_{k=0}^{\infty}a_k z^k\in\Dir$, 
\[
 (\Gamma_\mu f)(0)=\sum_{k=0}^{\infty}\gamma_{0,k}a_k=\sum_{k=0}^{\infty}\mu_k a_k.
\]
Setting $b_k=\sqrt{k+1}\,a_k$ for $k\ge 0$, we have
\[
 \|f\|_{\Dir}^2=\sum_{k=0}^{\infty}(k+1)|a_k|^2=\sum_{k=0}^{\infty}|b_k|^2=\|b\|_{\ell^2}^2,
\]
so $(a_k)_{k\ge 0}\mapsto b=(b_k)_{k\ge 0}$ is an isometric isomorphism from $\Dir$ onto $\ell^2$. Hence, for every $b=(b_k)_{k\ge 0}\in\ell^2$, the series
\[
 \sum_{k=0}^{\infty}\frac{\mu_k}{\sqrt{k+1}}\,b_k
\]
converges. For each $N\ge 0$, define the bounded linear functional $\Lambda_N:\ell^2\to\C$ by $\Lambda_N(b)=\sum_{k=0}^{N}\frac{\mu_k}{\sqrt{k+1}}\,b_k$. By the Cauchy--Schwarz inequality,
\[
 |\Lambda_N(b)|
 \le\left(\sum_{k=0}^{N}\frac{\mu_k^2}{k+1}\right)^{1/2}\left(\sum_{k=0}^{N}|b_k|^2\right)^{1/2}
 \le\left(\sum_{k=0}^{N}\frac{\mu_k^2}{k+1}\right)^{1/2}\|b\|_{\ell^2},
\]
with equality attained at $b_k^{(N)}=\frac{\mu_k}{\sqrt{k+1}}$ ($0\le k\le N$) and $b_k^{(N)}=0$ ($k>N$), so that
\[
 \|\Lambda_N\|_{(\ell^2)^*}=\left(\sum_{k=0}^{N}\frac{\mu_k^2}{k+1}\right)^{1/2}.
\]
Since $\sup_{N\ge 0}|\Lambda_N(b)|<\infty$ for every $b\in\ell^2$, the uniform boundedness principle implies $\sup_{N\ge 0}\|\Lambda_N\|_{(\ell^2)^*}<\infty$, and therefore
\[
 \sum_{k=0}^{\infty}\frac{\mu_k^2}{k+1}=\sup_{N\ge 0}\|\Lambda_N\|_{(\ell^2)^*}^2<\infty.
\]
By Fubini's theorem,
\[
 \mathcal{E}(\mu)
 =\int_{[0,1)}\int_{[0,1)}\sum_{k=0}^{\infty}\frac{(st)^k}{k+1}\,d\mu(s)\,d\mu(t)
 =\sum_{k=0}^{\infty}\frac{1}{k+1}\left(\int_{[0,1)}t^k\,d\mu(t)\right)^2
 =\sum_{k=0}^{\infty}\frac{\mu_k^2}{k+1}<\infty.
\]

Conversely, assume that $\mathcal{E}(\mu)<\infty$. Let $f(z)=\sum_{k=0}^{\infty}a_k z^k\in\Dir$, and set
\[
 \tilde{f}(z)=\sum_{k=0}^{\infty}|a_k|\,z^k, \qquad z\in\D.
\]
Then
\[
 \|\tilde{f}\|_{\Dir}^2=\sum_{k=0}^{\infty}(k+1)|a_k|^2=\|f\|_{\Dir}^2,
 \qquad
 |f(z)|=\left|\sum_{k=0}^{\infty}a_k z^k\right|\le\sum_{k=0}^{\infty}|a_k|\,|z|^k=\tilde{f}(|z|), \quad z\in\D,
\]
and $\tilde{f}$ is nondecreasing on $[0,1)$. Fix $0<R<1$. For $|z|\le R$ and $0\le t<1$, we have
\[
 |1-(1-t)z|\ge 1-(1-t)|z|\ge 1-(1-t)R\ge 1-R>0,
\]
and consequently
\[
 |\phi_t(z)|=\frac{t}{|1-(1-t)z|}\le\frac{t}{1-(1-t)R}=:r(t).
\]
Moreover,
\[
 1-r(t)=1-\frac{t}{1-(1-t)R}=\frac{1-(1-t)R-t}{1-(1-t)R}=\frac{(1-t)(1-R)}{1-(1-t)R}\ge(1-R)(1-t)>0,
\]
so $r(t)\in[0,1)$. For all $s,t\in[0,1)$, since $1-st=(1-s)+s(1-t)\le(1-s)+(1-t)\le 2\max\{1-s,1-t\}$ and
\[
 1-r(s)r(t)=(1-r(s))+r(s)(1-r(t))\ge\max\{1-r(s),1-r(t)\},
\]
we deduce that
\[
 1-r(s)r(t)\ge\max\{1-r(s),1-r(t)\}\ge(1-R)\max\{1-s,1-t\}\ge\frac{1-R}{2}(1-st).
\]
Because $\log\frac{e}{1-st}\ge 1$ for all $s,t\in[0,1)$, it follows from the equivalence $\frac{1}{2}\log\frac{e}{1-xy}\le k_x(y)\le\log\frac{e}{1-xy}$ that
\begin{align*}
 k_{r(s)}(r(t))
 \le\log\frac{e}{1-r(s)r(t)}
 &\le\log\frac{2e}{(1-R)(1-st)}\\
 &=\log\frac{2}{1-R}+\log\frac{e}{1-st}\\
 &\le\left(1+\log\frac{2}{1-R}\right)\log\frac{e}{1-st}
 \le C_R\,k_s(t),
\end{align*}
where $C_R=2\bigl(1+\log\frac{2}{1-R}\bigr)>0$.

For $|z|\le R$, we have
\[
 |T_t f(z)|=\frac{|f(\phi_t(z))|}{|1-(1-t)z|}\le\frac{\tilde{f}(|\phi_t(z)|)}{1-R}\le\frac{\tilde{f}(r(t))}{1-R}.
\]
Applying Fubini's theorem and the Cauchy--Schwarz inequality, we obtain
\begin{align*}
 \int_{[0,1)}\sup_{|z|\le R}|T_t f(z)|\,d\mu(t)
 &\le\frac{1}{1-R}\int_{[0,1)}\tilde{f}(r(t))\,d\mu(t)\\
 &=\frac{1}{1-R}\sum_{k=0}^{\infty}|a_k|\int_{[0,1)}r(t)^k\,d\mu(t)\\
 &\le\frac{1}{1-R}\left(\sum_{k=0}^{\infty}(k+1)|a_k|^2\right)^{1/2}
   \left(\sum_{k=0}^{\infty}\frac{1}{k+1}\left(\int_{[0,1)}r(t)^k\,d\mu(t)\right)^2\right)^{1/2}\\
 &=\frac{\|f\|_{\Dir}}{1-R}
   \left(\int_{[0,1)}\int_{[0,1)}\sum_{k=0}^{\infty}\frac{(r(s)r(t))^k}{k+1}\,d\mu(s)\,d\mu(t)\right)^{1/2}\\
 &=\frac{\|f\|_{\Dir}}{1-R}
   \left(\int_{[0,1)}\int_{[0,1)}k_{r(s)}(r(t))\,d\mu(s)\,d\mu(t)\right)^{1/2}\\
 &\le\frac{C_R^{1/2}}{1-R}\|f\|_{\Dir}\,\mathcal{E}(\mu)^{1/2}<\infty.
\end{align*}
Thus $G(z)=\int_{[0,1)}T_t f(z)\,d\mu(t)$ is locally uniformly absolutely dominated on $\D$.

To verify analyticity of $G$ and differentiation under the integral sign, set $R'=\frac{1+R}{2}\in(R,1)$ and $M(t)=\sup_{|w|\le R'}|T_t f(w)|$, so $\int_{[0,1)}M(t)\,d\mu(t)<\infty$ by the estimate above with $R'$ in place of $R$. For any closed triangle $\triangle\subset\{|z|\le R\}$, Fubini's theorem and Cauchy's theorem for $T_t f\in H(\D)$ yield
\[
 \int_{\triangle}G(z)\,dz
 =\int_{\triangle}\left(\int_{[0,1)}T_t f(z)\,d\mu(t)\right)dz
 =\int_{[0,1)}\left(\int_{\triangle}T_t f(z)\,dz\right)d\mu(t)=0,
\]
so $G\in H(\D)$ by Morera's theorem. Furthermore, for $|z|\le R$, Cauchy's integral formula on $|w-z|=R'-R\subset\{|w|\le R'\}$ gives
\begin{equation*}
 (T_t f)'(z)=\frac{1}{2\pi i}\int_{|w-z|=R'-R}\frac{T_t f(w)}{(w-z)^2}\,dw,
\end{equation*}
which leads to the pointwise estimate
\begin{equation*}
 |(T_t f)'(z)|\le\frac{1}{2\pi}\int_0^{2\pi}\frac{M(t)}{(R'-R)^2}(R'-R)\,d\theta=\frac{M(t)}{R'-R},
\end{equation*}
Applying Cauchy's integral formula on $|w|=R'$ together with Fubini's theorem yields
\[
 G'(z)
 =\frac{1}{2\pi i}\int_{|w|=R'}\frac{G(w)}{(w-z)^2}\,dw
 =\int_{[0,1)}\left(\frac{1}{2\pi i}\int_{|w|=R'}\frac{T_t f(w)}{(w-z)^2}\,dw\right)d\mu(t)
 =\int_{[0,1)}(T_t f)'(z)\,d\mu(t).
\]

Next, for $z\in\D$ with $|z|\le R$, expanding $(1-(1-t)z)^{-k-1}=\sum_{n=0}^{\infty}\binom{n+k}{k}(1-t)^n z^n$ gives
\[
 T_t f(z)
 =\sum_{k=0}^{\infty}a_k t^k (1-(1-t)z)^{-k-1}
 =\sum_{k=0}^{\infty}\sum_{n=0}^{\infty}\binom{n+k}{k}t^k(1-t)^n a_k z^n.
\]
Since $\gamma_{n,k}=\binom{n+k}{k}\int_{[0,1)}t^k(1-t)^n\,d\mu(t)$, Fubini's theorem yields
\begin{align*}
 \sum_{n=0}^{\infty}\sum_{k=0}^{\infty}\gamma_{n,k}|a_k|\,|z|^n
 &=\int_{[0,1)}\sum_{k=0}^{\infty}|a_k|t^k\left(\sum_{n=0}^{\infty}\binom{n+k}{k}(1-t)^n|z|^n\right)d\mu(t)\\
 &=\int_{[0,1)}\frac{\tilde{f}(\phi_t(|z|))}{1-(1-t)|z|}\,d\mu(t)
 \le\frac{1}{1-R}\int_{[0,1)}\tilde{f}(r(t))\,d\mu(t)<\infty.
\end{align*}
By Fubini's theorem, the matrix series \eqref{eq:def-Hmu} converges absolutely on $\D$ and satisfies
\[
 (\Gamma_\mu f)(z)
 =\sum_{n=0}^{\infty}\left(\sum_{k=0}^{\infty}\gamma_{n,k}a_k\right)z^n
 =\int_{[0,1)}T_t f(z)\,d\mu(t)=G(z),
\]
which proves \eqref{eq:int-rep}.

Finally, at $z=0$ we have $(\Gamma_\mu f)(0)=\sum_{k=0}^{\infty}\mu_k a_k$. By the Cauchy--Schwarz inequality,
\[
 |(\Gamma_\mu f)(0)|
 \le\left(\sum_{k=0}^{\infty}\frac{\mu_k^2}{k+1}\right)^{1/2}
   \left(\sum_{k=0}^{\infty}(k+1)|a_k|^2\right)^{1/2}
 =\mathcal{E}(\mu)^{1/2}\|f\|_{\Dir},
\]
so $\sup_{\|f\|_{\Dir}\le 1}|(\Gamma_\mu f)(0)|\le\mathcal{E}(\mu)^{1/2}$. If $\mu\ne 0$, then $\mathcal{E}(\mu)>0$, and the unit vector
\[
 f(z)=\mathcal{E}(\mu)^{-1/2}\sum_{k=0}^{\infty}\frac{\mu_k}{k+1}z^k
\]
satisfies
\[
 \|f\|_{\Dir}^2=\mathcal{E}(\mu)^{-1}\sum_{k=0}^{\infty}(k+1)\frac{\mu_k^2}{(k+1)^2}
 =\mathcal{E}(\mu)^{-1}\sum_{k=0}^{\infty}\frac{\mu_k^2}{k+1}=1
\]
and
\[
 (\Gamma_\mu f)(0)=\mathcal{E}(\mu)^{-1/2}\sum_{k=0}^{\infty}\mu_k\frac{\mu_k}{k+1}
 =\mathcal{E}(\mu)^{-1/2}\mathcal{E}(\mu)=\mathcal{E}(\mu)^{1/2},
\]
so equality holds in \eqref{eq:origin-norm}. For $\mu=0$, we have $\mu_k=0$ for all $k\ge 0$ and $\mathcal{E}(\mu)=0$, so both sides of \eqref{eq:origin-norm} vanish.
\end{proof}

We next introduce test functions in $\Dir$ for the necessity of \eqref{eq:bounded} and the lower bound for the essential norm.

\begin{lemma}\label{lem:test-hr}
For $0<r<1$, set $L_r=\bigl(\log\frac{1}{1-r^2}\bigr)^{1/2}$ and define
\begin{equation}\label{eq:hr-def}
 h_r^{\Dir}(z)=\frac{1}{L_r}\log\frac{1}{1-rz}=\frac{1}{L_r}\sum_{k=1}^{\infty}\frac{r^k}{k}z^k,
 \qquad z\in\D.
\end{equation}
Then:
\begin{enumerate}
 \item[\textup{(i)}] $h_r^{\Dir}\in\Dir$ has nonnegative Taylor coefficients, $\Dir(h_r^{\Dir})=1$, and $\|h_r^{\Dir}\|_{\Dir}\to 1$ as $r\to 1$.
 \item[\textup{(ii)}] $h_r^{\Dir}\to 0$ weakly in $\Dir$ as $r\to 1$.
 \item[\textup{(iii)}] For every finite positive Borel measure $\mu$ on $[0,1)$ and every $0<\delta<1/2$,
 \begin{equation}\label{eq:hr-lim}
  \lim_{r\to 1}\Dir\!\left(\int_{[\delta,1-\delta]}T_t h_r^{\Dir}\,d\mu(t)\right)^{1/2}
  =\int_{[\delta,1-\delta]}\frac{1}{t}\,d\mu(t).
 \end{equation}
\end{enumerate}
\end{lemma}

\begin{proof}
(i) From \eqref{eq:hr-def}, $h_r^{\Dir}(z)=\sum_{k=0}^{\infty}a_k z^k$ are $a_0=0$ and $a_k=\frac{r^k}{kL_r}>0$ for $k\ge 1$. Note that $L_r>0$ for $0<r<1$ and $L_r\to\infty$ as $r\to 1$. Computing directly gives
\[
 \Dir(h_r^{\Dir})=\sum_{k=1}^{\infty}k|a_k|^2
 =\frac{1}{L_r^2}\sum_{k=1}^{\infty}k\frac{r^{2k}}{k^2}
 =\frac{1}{L_r^2}\sum_{k=1}^{\infty}\frac{(r^2)^k}{k}
 =\frac{1}{L_r^2}\log\frac{1}{1-r^2}=1
\]
and
\[
 \|h_r^{\Dir}\|_{H^2}^2=\sum_{k=0}^{\infty}|a_k|^2
 =\frac{1}{L_r^2}\sum_{k=1}^{\infty}\frac{r^{2k}}{k^2}
 \le\frac{1}{L_r^2}\sum_{k=1}^{\infty}\frac{1}{k^2}
 =\frac{\pi^2}{6L_r^2}\longrightarrow 0 \qquad (r\to 1).
\]
In particular, $h_r^{\Dir}\in\Dir$ and
\[
 \|h_r^{\Dir}\|_{\Dir}=\bigl(\Dir(h_r^{\Dir})+\|h_r^{\Dir}\|_{H^2}^2\bigr)^{1/2}
 =\bigl(1+\|h_r^{\Dir}\|_{H^2}^2\bigr)^{1/2}\longrightarrow 1 \qquad (r\to 1).
\]

(ii) Let $e_k(z)=z^k/\sqrt{k+1}$ ($k\ge 0$) be the standard orthonormal basis of $\Dir$. Since $a_0=0$, we have $\langle h_r^{\Dir},e_0\rangle_{\Dir}=0$, and for every $k\ge 1$,
\[
 \langle h_r^{\Dir},e_k\rangle_{\Dir}
 =(k+1)a_k\frac{1}{\sqrt{k+1}}
 =\frac{\sqrt{k+1}\,r^k}{kL_r}
 \le\frac{\sqrt{k+1}}{kL_r}\longrightarrow 0 \qquad (r\to 1).
\]
Let $g\in\Dir$ and $\varepsilon>0$. There exist $N\ge 1$ and $g_N=\sum_{k=0}^{N}c_k e_k$ such that $\|g-g_N\|_{\Dir}<\varepsilon$. By part~(i), $M:=\sup_{1/2<r<1}\|h_r^{\Dir}\|_{\Dir}<\infty$. Applying the Cauchy--Schwarz inequality, for all $r\in(1/2,1)$ we obtain
\begin{align*}
 |\langle h_r^{\Dir},g\rangle_{\Dir}|
 &\le|\langle h_r^{\Dir},g-g_N\rangle_{\Dir}|+|\langle h_r^{\Dir},g_N\rangle_{\Dir}|\\
 &\le\|h_r^{\Dir}\|_{\Dir}\|g-g_N\|_{\Dir}+\sum_{k=0}^{N}|c_k|\,|\langle h_r^{\Dir},e_k\rangle_{\Dir}|\\
 &\le M\varepsilon+\sum_{k=1}^{N}|c_k|\,\frac{\sqrt{k+1}\,r^k}{kL_r}.
\end{align*}
Taking $\limsup_{r\to 1}$ gives $\limsup_{r\to 1}|\langle h_r^{\Dir},g\rangle_{\Dir}|\le M\varepsilon$. Since $\varepsilon>0$ is arbitrary, $\lim_{r\to 1}\langle h_r^{\Dir},g\rangle_{\Dir}=0$, so $h_r^{\Dir}\to 0$ weakly in $\Dir$ as $r\to 1$.

(iii) Fix $0<\delta<1/2$ and $t\in[\delta,1-\delta]$. Since $\phi_t(z)=\frac{t}{1-(1-t)z}$, we have
\[
 \frac{1}{1-(1-t)z}=\frac{\phi_t(z)}{t}=\frac{1}{t}-\frac{1-\phi_t(z)}{t},
\]
and hence
\begin{equation}\label{eq:Tt-split}
 T_t h_r^{\Dir}(z)=\frac{1}{t}h_r^{\Dir}(\phi_t(z))-E_{r,t}^{(2)}(z),
 \qquad
 E_{r,t}^{(2)}(z):=\frac{1-\phi_t(z)}{t}h_r^{\Dir}(\phi_t(z)).
\end{equation}
Set $\rho_{r,t}=\frac{1-t}{1-rt}$. Since $0<r<1$ and $0<t<1$, we have $0<1-t<1-rt$, so $\rho_{r,t}\in(0,1)$. A direct calculation gives
\[
 1-r\phi_t(z)=1-\frac{rt}{1-(1-t)z}
 =\frac{(1-rt)-(1-t)z}{1-(1-t)z}
 =(1-rt)\frac{1-\rho_{r,t}z}{1-(1-t)z}.
\]
Since $|r\phi_t(z)|<1$, $|\rho_{r,t}z|<1$, $|(1-t)z|<1$, and $1-rt>0$ for all $z\in\D$,  yields
\begin{align}
 h_r^{\Dir}(\phi_t(z))
 &=\frac{1}{L_r}\log\frac{1}{1-r\phi_t(z)}
 =\frac{1}{L_r}\log\frac{1-(1-t)z}{(1-rt)(1-\rho_{r,t}z)}\nonumber\\
 &=u_{r,t}(z)+E_{r,t}^{(1)}(z)-\frac{\log(1-rt)}{L_r},\label{eq:hr-phi-split}
\end{align}
where
\[
 u_{r,t}(z):=\frac{1}{L_r}\log\frac{1}{1-\rho_{r,t}z},
 \qquad
 E_{r,t}^{(1)}(z):=\frac{1}{L_r}\log(1-(1-t)z).
\]
Expanding $E_{r,t}^{(1)}(z)=-\frac{1}{L_r}\sum_{k=1}^{\infty}\frac{(1-t)^k}{k}z^k$, we see that for $t\in[\delta,1-\delta]$, since $1-(1-t)^2=t(2-t)\ge\delta(2-t)\ge\delta$,
\[
 \Dir(E_{r,t}^{(1)})
 =\frac{1}{L_r^2}\sum_{k=1}^{\infty}k\frac{(1-t)^{2k}}{k^2}
 =\frac{1}{L_r^2}\log\frac{1}{1-(1-t)^2}
 \le\frac{1}{L_r^2}\log\frac{1}{\delta}\longrightarrow 0 \qquad (r\to 1),
\]
uniformly for $t\in[\delta,1-\delta]$.

Next, for $s,t\in[\delta,1-\delta]$ and $1/2<r<1$, we have $1-rt\le 1$, $1-rt>1-t\ge\delta$, and $t<1$, so
\[
 1-\rho_{r,t}=1-\frac{1-t}{1-rt}=\frac{t(1-r)}{1-rt}
 \implies
 \delta(1-r)\le 1-\rho_{r,t}\le\frac{1}{\delta}(1-r).
\]
Using $1-\rho_{r,s}\rho_{r,t}=(1-\rho_{r,s})+\rho_{r,s}(1-\rho_{r,t})$ and $0<\rho_{r,s}<1$, it follows that
\[
 \delta(1-r)\le 1-\rho_{r,s}\le 1-\rho_{r,s}\rho_{r,t}\le(1-\rho_{r,s})+(1-\rho_{r,t})\le\frac{2}{\delta}(1-r).
\]
Consequently,
\[
 \log\frac{1}{1-r}+\log\frac{\delta}{2}
 \le\log\frac{1}{1-\rho_{r,s}\rho_{r,t}}
 \le\log\frac{1}{1-r}+\log\frac{1}{\delta}.
\]
Since $u_{r,t}'(z)=\frac{1}{L_r}\sum_{k=1}^{\infty}\rho_{r,t}^k z^{k-1}$ and $\int_{\D}z^{j-1}\overline{z^{k-1}}\,dA(z)=\frac{\delta_{j,k}}{k}$ ($j,k\ge 1$), Parseval's identity yields
\[
 \int_{\D}u_{r,s}'(z)\overline{u_{r,t}'(z)}\,dA(z)
 =\frac{1}{L_r^2}\sum_{k=1}^{\infty}\frac{(\rho_{r,s}\rho_{r,t})^k}{k}
 =\frac{1}{L_r^2}\log\frac{1}{1-\rho_{r,s}\rho_{r,t}}.
\]
Writing $L_r^2=\log\frac{1}{1-r^2}=\log\frac{1}{1-r}-\log(1+r)$, we obtain for all $s,t\in[\delta,1-\delta]$ and $r\in(1/2,1)$:
\[
 \frac{\log\frac{1}{1-r}+\log\frac{\delta}{2}}{\log\frac{1}{1-r}-\log(1+r)}
 \le\int_{\D}u_{r,s}'(z)\overline{u_{r,t}'(z)}\,dA(z)
 \le\frac{\log\frac{1}{1-r}+\log\frac{1}{\delta}}{\log\frac{1}{1-r}-\log(1+r)}.
\]
Since both bounds are independent of $s,t\in[\delta,1-\delta]$ and converge to $1$ as $r\to 1$, we have
\[
 \lim_{r\to 1}\int_{\D}u_{r,s}'(z)\overline{u_{r,t}'(z)}\,dA(z)=1
\]
uniformly for $s,t\in[\delta,1-\delta]$. Moreover, for each fixed $r\in(0,1)$,
\[
 \int_{[\delta,1-\delta]}\frac{1}{t}\|u_{r,t}'\|_{L^2(\D,dA)}\,d\mu(t)
 \le\frac{\mu([\delta,1-\delta])}{\delta L_r}\left(\log\frac{1}{\delta(1-r)}\right)^{1/2}<\infty.
\]
Hence differentiation under the integral sign and Fubini's theorem give
\begin{align*}
 \Dir\!\left(\int_{[\delta,1-\delta]}\frac{u_{r,t}}{t}\,d\mu(t)\right)
 &=\int_{\D}\left|\int_{[\delta,1-\delta]}\frac{u_{r,t}'(z)}{t}\,d\mu(t)\right|^2 dA(z)\\
 &=\int_{[\delta,1-\delta]}\int_{[\delta,1-\delta]}
   \frac{1}{st}\left(\int_{\D}u_{r,s}'(z)\overline{u_{r,t}'(z)}\,dA(z)\right)d\mu(s)\,d\mu(t)\\
 &\longrightarrow\int_{[\delta,1-\delta]}\int_{[\delta,1-\delta]}\frac{1}{st}\,d\mu(s)\,d\mu(t)
 =\left(\int_{[\delta,1-\delta]}\frac{1}{t}\,d\mu(t)\right)^2
 \qquad (r\to 1).
\end{align*}

It remains to estimate $E_{r,t}^{(2)}(z)=\frac{1}{t}(g\circ\phi_t)(z)$, where $g(w):=(1-w)h_r^{\Dir}(w)$. Since $\phi_t:\D\to\D$ is univalent and analytic, Lemma~\ref{lem:univalent} gives
\[
 \Dir(E_{r,t}^{(2)})^{1/2}=\frac{1}{t}\Dir(g\circ\phi_t)^{1/2}\le\frac{1}{t}\Dir(g)^{1/2}.
\]
Differentiating $g$ yields
\[
 g'(w)=-h_r^{\Dir}(w)+(1-w)(h_r^{\Dir})'(w)
 =\frac{1}{L_r}\left(-\log\frac{1}{1-rw}+\frac{r(1-w)}{1-rw}\right).
\]
For every $\zeta=e^{i\theta}\in\T$, we have $|1-\zeta|^2=4\sin^2\frac{\theta}{2}$ and
\[
 |1-r\zeta|^2=(1-r)^2+4r\sin^2\frac{\theta}{2}\ge 4r\sin^2\frac{\theta}{2}=r|1-\zeta|^2,
\]
so $\bigl|\frac{r(1-\zeta)}{1-r\zeta}\bigr|\le\sqrt{r}$ on $\T$. Since $w\mapsto\frac{r(1-w)}{1-rw}$ is analytic on a neighborhood of $\overline{\D}$, the maximum modulus principle gives $\bigl|\frac{r(1-w)}{1-rw}\bigr|\le\sqrt{r}\le 1$ for all $w\in\D$, and therefore
\[
 \left(\int_{\D}\left|\frac{r(1-w)}{1-rw}\right|^2 dA(w)\right)^{1/2}
 \le\left(\int_{\D}1\,dA(w)\right)^{1/2}=1.
\]
On the other hand, using $\log\frac{1}{1-rw}=\sum_{k=1}^{\infty}\frac{r^k}{k}w^k$ and $\int_{\D}w^j\overline{w^k}\,dA(w)=\frac{\delta_{j,k}}{k+1}$, we obtain
\[
 \int_{\D}\left|\log\frac{1}{1-rw}\right|^2 dA(w)
 =\sum_{k=1}^{\infty}\frac{r^{2k}}{k^2(k+1)}
 \le\sum_{k=1}^{\infty}\frac{1}{k^2}=\frac{\pi^2}{6}.
\]
By Minkowski's inequality in $L^2(\D,dA)$,
\begin{align*}
 \Dir(g)^{1/2}=\|g'\|_{L^2(\D,dA)}
 &\le\frac{1}{L_r}\left(\left\|\log\frac{1}{1-rw}\right\|_{L^2(\D,dA)}
   +\left\|\frac{r(1-w)}{1-rw}\right\|_{L^2(\D,dA)}\right)\\
 &\le\frac{1}{L_r}\left(\frac{\pi}{\sqrt{6}}+1\right)\longrightarrow 0 \qquad (r\to 1).
\end{align*}
Since $1/t\le 1/\delta$ on $[\delta,1-\delta]$, Minkowski's 
inequality yields
\[
 \Dir\!\left(\int_{[\delta,1-\delta]}E_{r,t}^{(2)}\,d\mu(t)\right)^{1/2}
 \le\int_{[\delta,1-\delta]}\Dir(E_{r,t}^{(2)})^{1/2}\,d\mu(t)
 \le\frac{\mu([\delta,1-\delta])}{\delta}\Dir(g)^{1/2}\longrightarrow 0
\]
and
\[
 \Dir\!\left(\int_{[\delta,1-\delta]}\frac{E_{r,t}^{(1)}}{t}\,d\mu(t)\right)^{1/2}
 \le\int_{[\delta,1-\delta]}\frac{1}{t}\Dir(E_{r,t}^{(1)})^{1/2}\,d\mu(t)
 \le\frac{\mu([\delta,1-\delta])}{\delta L_r}\left(\log\frac{1}{\delta}\right)^{1/2}\longrightarrow 0
\]
as $r\to 1$.

Finally, substituting \eqref{eq:hr-phi-split} into \eqref{eq:Tt-split} and integrating over $[\delta,1-\delta]$ with respect to $\mu$, we obtain
\[
 \int_{[\delta,1-\delta]}T_t h_r^{\Dir}\,d\mu(t)
 =\int_{[\delta,1-\delta]}\frac{u_{r,t}}{t}\,d\mu(t)
 +\int_{[\delta,1-\delta]}\frac{E_{r,t}^{(1)}}{t}\,d\mu(t)
 -\int_{[\delta,1-\delta]}E_{r,t}^{(2)}\,d\mu(t)
 +C_r,
\]
where $C_r:=-\int_{[\delta,1-\delta]}\frac{\log(1-rt)}{tL_r}\,d\mu(t)$ is a constant independent of $z$ (so $\Dir(C_r)=0$). By the triangle inequality for $\Dir(\cdot)^{1/2}$,
\begin{multline*}
 \left|\Dir\!\left(\int_{[\delta,1-\delta]}T_t h_r^{\Dir}\,d\mu(t)\right)^{1/2}
 -\Dir\!\left(\int_{[\delta,1-\delta]}\frac{u_{r,t}}{t}\,d\mu(t)\right)^{1/2}\right|\\
 \le\Dir\!\left(\int_{[\delta,1-\delta]}\frac{E_{r,t}^{(1)}}{t}\,d\mu(t)\right)^{1/2}
 +\Dir\!\left(\int_{[\delta,1-\delta]}E_{r,t}^{(2)}\,d\mu(t)\right)^{1/2}
 \longrightarrow 0 \qquad (r\to 1).
\end{multline*}
Combining this with the limit for $\Dir\bigl(\int_{[\delta,1-\delta]}\frac{u_{r,t}}{t}\,d\mu(t)\bigr)$ proves \eqref{eq:hr-lim}.
\end{proof}

\section{Proofs of the main results}\label{sec:proofs}
\begin{proof}[Proof of Theorem \ref{thm:Hmu-main}]
Assume first that \eqref{eq:Hmu-bounded-cond} holds. Since $1/0=+\infty$,
the finiteness of $\int_{[0,1)}t^{-1}\,d\mu(t)$
forces $\mu(\{0\})=0$. Thus, we may regard $\mu$
as a measure on $(0,1)$. By Lemma~\ref{lem:well-defined},
differentiation under the integral sign is justified under \eqref{eq:log-moment}, and we obtain 
\begin{equation}\label{eq:Hmu-derivative-proof}
(\Gamma_\mu f)'(z)
=\int_{[0,1)}\Bigg(
\frac{1-t}{(1-(1-t)z)^2}f(\phi_t(z))
+\frac{t(1-t)}{(1-(1-t)z)^3}
f'(\phi_t(z))
\Bigg)\,d\mu(t),
\qquad z\in\mathbb D.
\end{equation}
In the present case the integral may be restricted to $(0,1)$. For each fixed $t \in (0,1)$,
\[
\phi_t(\D) = \left\{w \in \C : \left|w - \frac{1}{2-t}\right| < \frac{1-t}{2-t}\right\}
\]
is the open disc centered at $\frac{1}{2-t}$ with radius $\frac{1-t}{2-t}$, and for every $0<t<1$, $\phi_t(\D) \subset \D$. Define $F(w) = w f(w)$ for $f\in Q_p$. Then $F(0) = 0$, $\|F\|_{Q_p} \le C_p \|f\|_{Q_p}$ by \eqref{eq:mult-by-z} and
\[
T_t f(z) = \frac{f(\phi_t(z))}{1-(1-t)z}
= \frac{1}{t}\frac{t}{1-(1-t)z} f(\phi_t(z))
= \frac{1}{t}(F \circ \phi_t)(z).
\]
Fix $a \in \D$. Applying the Schwarz--Pick lemma to the analytic self-map $\phi_t : \D \to \D$ gives $|\varphi_{\phi_t(a)}(\phi_t(z))| \le |\varphi_a(z)|$ for all $z \in \D$, and taking reciprocals and logarithms yields
\[
g(z,a) = \log\frac{1}{|\varphi_a(z)|} \le \log\frac{1}{|\varphi_{\phi_t(a)}(\phi_t(z))|} = g(\phi_t(z), \phi_t(a)), \qquad z \in \D.
\]
Using $(T_t f)'(z) = \frac{1}{t} F'(\phi_t(z))\phi_t'(z)$ and making the change of variables $w = \phi_t(z)$, we obtain
\begin{align}\label{eq:Tt-seminorm-direct}
\left(\int_\D |(T_t f)'(z)|^2 g(z,a)^p \,dA(z)\right)^{1/2}
&= \frac{1}{t}\left(\int_\D |F'(\phi_t(z))|^2 g(z,a)^p |\phi_t'(z)|^2 \,dA(z)\right)^{1/2} \nonumber \\
&\le \frac{1}{t}\left(\int_\D |F'(\phi_t(z))|^2 g(\phi_t(z), \phi_t(a))^p |\phi_t'(z)|^2 \,dA(z)\right)^{1/2} \nonumber \\
&= \frac{1}{t}\left(\int_{\phi_t(\D)} |F'(w)|^2 g(w, \phi_t(a))^p \,dA(w)\right)^{1/2} \nonumber \\
&\le \frac{1}{t}\left(\int_\D |F'(w)|^2 g(w, \phi_t(a))^p \,dA(w)\right)^{1/2} \nonumber \\
&\le \frac{1}{t}\|F\|_{Q_p}
\le \frac{C_p}{t}\|f\|_{Q_p}. 
\end{align}
Applying Minkowski's integral inequality to $(\Gamma_\mu f)'(z) = \int_{(0,1)} (T_t f)'(z)\,d\mu(t)$ with respect to the positive measure $g(z,a)^p dA(z)$ on $\D$ and $d\mu(t)$ on $(0,1)$, together with \eqref{eq:Tt-seminorm-direct}, yields
\begin{align}
\left(\int_\D |(\Gamma_\mu f)'(z)|^2 g(z,a)^p \,dA(z)\right)^{1/2}
&= \left(\int_\D \left|\int_{(0,1)} (T_t f)'(z)\,d\mu(t)\right|^2 g(z,a)^p \,dA(z)\right)^{1/2} \nonumber \\
&\le \int_{(0,1)} \left(\int_\D |(T_t f)'(z)|^2 g(z,a)^p \,dA(z)\right)^{1/2} d\mu(t) \nonumber \\
&\le C_p \|f\|_{Q_p} \int_{(0,1)} \frac{1}{t}\,d\mu(t). \label{eq:Hmu-seminorm-upper}
\end{align}
At the origin $z = 0$, we have $\phi_t(0) = t$ and $T_t f(0) = f(t)$. Therefore, \eqref{eq:growth-estimate} gives
\begin{equation} \label{eq:Hmu-origin-upper}
|(\Gamma_\mu f)(0)|
= \left|\int_{(0,1)} f(t)\,d\mu(t)\right| \le \int_{(0,1)} |f(t)|\,d\mu(t)
\le C_p \|f\|_{Q_p} \int_{(0,1)} \log\frac{e}{1-t}\,d\mu(t). 
\end{equation}
Taking the supremum over $a \in \D$ in \eqref{eq:Hmu-seminorm-upper} and adding \eqref{eq:Hmu-origin-upper} proves that $\Gamma_\mu$ is bounded on $Q_p$ and satisfies the upper bound
\[
\|\Gamma_\mu\|_{Q_p\to Q_p} \le C_p \left(\int_{[0,1)} \frac{1}{t}\,d\mu(t) + \int_{[0,1)} \log\frac{e}{1-t}\,d\mu(t)\right).
\]

Conversely, assume that $\Gamma_\mu$ is bounded on $Q_p$. Since $Q_p \subset H(\D)$, Lemma \ref{lem:well-defined} yields \eqref{eq:log-moment} and \eqref{eq:integral-reps}, and justifies the derivative formula \eqref{eq:Hmu-derivative-proof}. By Lemma \ref{lem:test-functions}, evaluating $\Gamma_\mu$ on $\ell(z) = \log\frac{e}{1-z} \in Q_p$ at $z = 0$ gives
\begin{equation}\label{eq:B-lower-bound}
\int_{[0,1)} \log\frac{e}{1-t}\,d\mu(t)
= \int_{[0,1)} \ell(t)\,d\mu(t)
= (\Gamma_\mu\ell)(0)
\le \|\Gamma_\mu\ell\|_{Q_p}
\le \|\Gamma_\mu\|_{Q_p\to Q_p} \|\ell\|_{Q_p}.
\end{equation}
If $\mu(\{0\}) > 0$, then evaluating \eqref{eq:Hmu-derivative-proof} on the constant function $1 \in Q_p$ at $z = r \in (0,1)$ gives
\[
(\Gamma_\mu 1)'(r) = \int_{[0,1)} \frac{1-t}{(1-(1-t)r)^2}\,d\mu(t)
= \frac{\mu(\{0\})}{(1-r)^2} + \int_{(0,1)} \frac{1-t}{(1-(1-t)r)^2}\,d\mu(t)
\ge \frac{\mu(\{0\})}{(1-r)^2}.
\]
Multiplying by $1 - r^2 = (1-r)(1+r)$ and applying \eqref{eq:Qp-in-Bloch} yields
\[
\mu(\{0\})\frac{1+r}{1-r} \le (1 - r^2)|(\Gamma_\mu 1)'(r)| \le \|\Gamma_\mu 1\|_{\B} \le C_p \|\Gamma_\mu 1\|_{Q_p} < \infty
\]
for all $0 < r < 1$, which cannot hold as $r \to 1$. Thus $\mu(\{0\}) = 0$.

For $0 < t < 1$,
\[
1 - \phi_t(r) = 1 - \frac{t}{1-(1-t)r} = \frac{1 - (1-t)r - t}{1-(1-t)r} = \frac{(1-t)(1-r)}{1-(1-t)r},
\]
and hence
\[
\ell'(\phi_t(r)) = \frac{1}{1 - \phi_t(r)} = \frac{1-(1-t)r}{(1-t)(1-r)}.
\]
Since both terms in \eqref{eq:Hmu-derivative-proof} are nonnegative on $(0,1)$ when $f = \ell$ and $z = r \in (0,1)$, dropping the first term gives
\begin{align*}
(\Gamma_\mu\ell)'(r)
&\ge \int_{(0,1)} \frac{t(1-t)}{(1-(1-t)r)^3}\ell'(\phi_t(r))\,d\mu(t) \\
&= \int_{(0,1)} \frac{t(1-t)}{(1-(1-t)r)^3}\cdot \frac{1-(1-t)r}{(1-t)(1-r)}\,d\mu(t) \\
&= \frac{1}{1-r}\int_{(0,1)} \frac{t}{(1-(1-t)r)^2}\,d\mu(t).
\end{align*}
Multiplying by $1-r$ and applying \eqref{eq:Qp-in-Bloch} gives, for all $0 < r < 1$,
\[
\int_{(0,1)} \frac{t}{(1-(1-t)r)^2}\,d\mu(t)
\le (1-r)(\Gamma_\mu\ell)'(r)
\le (1-r^2)|(\Gamma_\mu\ell)'(r)|
\le C_p \|\Gamma_\mu\|_{Q_p\to Q_p} \|\ell\|_{Q_p}.
\]
For each $t \in (0,1)$, $\lim_{r\to 1} \frac{t}{(1-(1-t)r)^2} = \frac{1}{t}$. Applying Fatou's lemma as $r \to 1$ yields
\begin{equation}\label{eq:A-lower-bound}
\int_{(0,1)} \frac{1}{t}\,d\mu(t)
\le \liminf_{r\to 1} \int_{(0,1)} \frac{t}{(1-(1-t)r)^2}\,d\mu(t)
\le C_p \|\Gamma_\mu\|_{Q_p\to Q_p} \|\ell\|_{Q_p}.
\end{equation}
Combining \eqref{eq:B-lower-bound} and \eqref{eq:A-lower-bound} proves \eqref{eq:Hmu-bounded-cond} and \eqref{eq:Hmu-norm}.

Assume that \eqref{eq:Hmu-bounded-cond} holds. Then $\mu(\{0\})=0$. If $\mu=0$,
then $\Gamma_\mu=0$ is compact. Suppose that $\mu\ne0$. Choose a sequence $s_j\in(1/\sqrt{2},1)$ with $s_j\to1$, and set
\[
r_j=1-(1-s_j)^2,\qquad u_j=f_{r_j},
\]
where $f_r$ is defined in~\eqref{eq:def-fr}. By Lemma~\ref{lem:test-functions},
$\{u_j\}$ is bounded in $Q_p$. Lemma~\ref{lem:local-null} also gives
$\Gamma_\mu u_j\to0$ locally uniformly on $\D$. For a fixed $t\in(0,1)$, we have
\[
1-r_j\phi_t(s_j)
=(1-s_j)\frac{(1-t)+t(1-s_j)}{1-(1-t)s_j}.
\]
Consequently,
\[
\frac{\ell_{r_j}(\phi_t(s_j))}
{\log\frac{e}{1-r_j}}\longrightarrow\frac12
\qquad (j\to\infty).
\]
Since
\[
f_{r_j}'(w)
=\frac{2r_j\ell_{r_j}(w)}{(1-r_jw)\log\frac{e}{1-r_j}},
\]
we obtain
\[
\lim_{j\to\infty}
(1-s_j)\frac{t(1-t)}{(1-(1-t)s_j)^3}
 f_{r_j}'(\phi_t(s_j))=\frac1t.
\]
For $x\in[0,1)$, both $f_{r_j}(x)$ and $f_{r_j}'(x)$ are nonnegative.
Thus both terms in~\eqref{eq:Hmu-derivative-proof} are nonnegative at
$z=s_j$. Fatou's lemma therefore yields
\[
\liminf_{j\to\infty}(1-s_j)(\Gamma_\mu u_j)'(s_j)
\ge \int_{(0,1)}\frac1t\,d\mu(t)>0,
\]
where the strict positivity follows from $\mu\ne0$ and $\mu(\{0\})=0$.

Suppose that $\Gamma_\mu$ is compact on $Q_p$.
Since $\{u_j\}$ is bounded in $Q_p$, every subsequence
of $\{\Gamma_\mu u_j\}$ admits a further subsequence,
denoted by $\{\Gamma_\mu u_{j_k}\}$, such that
\[
\|\Gamma_\mu u_{j_k}-g\|_{Q_p}\longrightarrow0
\]
for some $g\in Q_p$. By~\eqref{eq:growth-estimate},
for every $0<R<1$,
\[
\sup_{|z|\leq R}|(\Gamma_\mu u_{j_k})(z)-g(z)|
\leq C_p\log\frac{e}{1-R}
\|\Gamma_\mu u_{j_k}-g\|_{Q_p}
\longrightarrow0.
\]
Since Lemma~\ref{lem:local-null} gives
$\Gamma_\mu u_j\to0$ locally uniformly on $\D$,
the uniqueness of the limit yields $g\equiv0$.
Thus every subsequence of $\{\Gamma_\mu u_j\}$
admits a further subsequence converging to zero in $Q_p$.
Consequently,
\[
\|\Gamma_\mu u_j\|_{Q_p}\longrightarrow0.
\]
On the other hand, by~\eqref{eq:Qp-in-Bloch},
\begin{equation*}
(1-s_j)|(\Gamma_\mu u_j)'(s_j)|\le (1-s_j^2)|(\Gamma_\mu u_j)'(s_j)|\le \|\Gamma_\mu u_j\|_{\B}\le C_p\|\Gamma_\mu u_j\|_{Q_p}\longrightarrow0,
\end{equation*}
which contradicts the preceding positive lower bound. Thus $\Gamma_\mu$
is not compact whenever $\mu\ne0$. This proves that $\Gamma_\mu$ is
compact on $Q_p$ if and only if $\mu=0$.

It remains to prove the essential norm identity~\eqref{eq:Hmu-ess-norm} on $Q_p$.
Fix $0<\delta<1/2$ and set
\[
\mu=\mu_1+\mu_2,\qquad
\mu_1:=\mu|_{[\delta,1-\delta]},
\qquad
\mu_2:=\mu|_{(0,\delta)\cup(1-\delta,1)}.
\]
For $0<t<1$, the identity
\[
T_tf(z)=\frac1t f(\phi_t(z))+R_tf(z)
\]
follows from the definition of $R_t$. Hence
\[
\Gamma_{\mu_1}f
=
\int_{[\delta,1-\delta]}\frac1t f(\phi_t(\,\cdot\,))\,d\mu(t)
+R_{\mu_1}f.
\]
Define the rank-one operator
\[
P_{\mu_1}f
:=
\left(\int_{[\delta,1-\delta]}\frac{f(t)}{t}\,d\mu(t)\right)\mathbf 1,
\qquad
K_\delta:=R_{\mu_1}+P_{\mu_1}.
\]
Here $\mathbf{1}$ denotes the constant function $\mathbf{1}(z)=1$
for all $z\in\mathbb{D}$. Since $t$ stays away
from $0$ and $1$, the functional defining $P_{\mu_1}$ is bounded. Lemma~\ref{lem:Gamma-R-compact} shows that $R_{\mu_1}$
is compact, and hence $K_\delta$ is compact. Moreover, $((\Gamma_{\mu_1}-K_\delta)f)(0)=0$.
By Lemma~\ref{lem:Gamma-comp-contract} and Minkowski's inequality,
\begin{align*}
\|(\Gamma_{\mu_1}-K_\delta)f\|_{Q_p}
&=
\left\|
\int_{[\delta,1-\delta]}\frac1t f\circ\phi_t\,d\mu(t)
\right\|_{Q_p,*}\\
&\le
\int_{[\delta,1-\delta]}\frac1t
\|f\circ\phi_t\|_{Q_p,*}\,d\mu(t)\\
&\le
\left(\int_{(0,1)}\frac1t\,d\mu(t)\right)\|f\|_{Q_p}.
\end{align*}
Consequently,
\[
\|\Gamma_\mu\|_{e,Q_p}
\le
\|\Gamma_\mu-K_\delta\|_{Q_p\to Q_p}
\le
\int_{(0,1)}\frac1t\,d\mu(t)
+\|\Gamma_{\mu_2}\|_{Q_p\to Q_p}.
\]
The norm estimate~\eqref{eq:Hmu-norm} and the integrability in
\eqref{eq:Hmu-bounded-cond} imply
\[
\|\Gamma_{\mu_2}\|_{Q_p\to Q_p}\longrightarrow0
\qquad(\delta\to0).
\]
Thus
\begin{equation}\label{eq:Gamma-Qp-ess-upper}
\|\Gamma_\mu\|_{e,Q_p}
\le \int_{(0,1)}\frac1t\,d\mu(t).
\end{equation}

For the reverse inequality, take any decreasing sequence $(\varepsilon_j)$ in $(0,1/4)$ with $\varepsilon_j\to0$
and use the functions $h_{\varepsilon_j}$ from
Lemma~\ref{lem:Gamma-test-weak-null}. Fix $\delta\in(0,1/2)$ and use
the same decomposition $\mu=\mu_1+\mu_2$. Put
\[
G_\varepsilon(z)
:=
\int_{[\delta,1-\delta]}
\frac1t h_\varepsilon(\phi_t(z))\,d\mu(t).
\]
Then
\[
\Gamma_{\mu_1}h_\varepsilon
=G_\varepsilon+R_{\mu_1}h_\varepsilon.
\]
Since $R_{\mu_1}$ is compact and $h_{\varepsilon_j}$ is weakly null,
\[
\|R_{\mu_1}h_{\varepsilon_j}\|_{Q_p}\longrightarrow0.
\]
For $j=1,2$, recall that $r_1=1-\varepsilon$ and
$r_2=1-\sqrt{\varepsilon}$. A direct calculation gives
\[
1-r_j\phi_t(z)
=
\frac{1-r_jt}{1-(1-t)z}\bigl(1-s_j(t)z\bigr),
\qquad
s_j(t):=\frac{1-t}{1-r_jt}.
\]
Therefore,
\[
h_\varepsilon(\phi_t(z))
=
\log\frac{1-r_2t}{1-r_1t}
+
\log\frac{1-s_2(t)z}{1-s_1(t)z}.
\]
Set
\[
a_\varepsilon:=1-\varepsilon^{3/4},
\qquad
\alpha_j(t,\varepsilon)
:=
\frac{s_j(t)-a_\varepsilon}{1-s_j(t)a_\varepsilon}.
\]
Composing with $\varphi_{a_\varepsilon}$ and differentiating, we obtain
\[
(G_\varepsilon\circ\varphi_{a_\varepsilon})'(w)
=
\sum_{n=0}^\infty c_{n+1}(\varepsilon)w^n,
\]
where
\[
c_n(\varepsilon)
=
(-1)^{n-1}
\int_{[\delta,1-\delta]}
\frac{\alpha_2(t,\varepsilon)^n-\alpha_1(t,\varepsilon)^n}{t}
\,d\mu(t).
\]
For $t\in[\delta,1-\delta]$,
\[
1-s_1(t)=\frac{t\varepsilon}{1-t+t\varepsilon}
\asymp_\delta\varepsilon,
\qquad
1-s_2(t)=\frac{t\sqrt{\varepsilon}}{1-t+t\sqrt{\varepsilon}}
\asymp_\delta\sqrt{\varepsilon}.
\]
Since $1-a_\varepsilon=\varepsilon^{3/4}$ lies between these two
scales, we have
\[
\alpha_1(t,\varepsilon)\longrightarrow1,
\qquad
\alpha_2(t,\varepsilon)\longrightarrow-1
\]
uniformly for $t\in[\delta,1-\delta]$. Thus, for every $n\ge1$,
\[
c_n(\varepsilon)\longrightarrow
(-1)^{n-1}\bigl((-1)^n-1\bigr)
\int_{[\delta,1-\delta]}\frac1t\,d\mu(t).
\]
Using~\eqref{eq:Gamma-Qp-Parseval} and Fatou's lemma for series, we get
\begin{align*}
\liminf_{\varepsilon\to0}\|G_\varepsilon\|_{Q_p,*}^2
&\ge
\liminf_{\varepsilon\to 0}
\frac{\Gamma(p+1)}{2^p}
\sum_{n=1}^\infty\frac{|c_n(\varepsilon)|^2}{n^{p+1}}\\
&\ge
\left(\int_{[\delta,1-\delta]}\frac1t\,d\mu(t)\right)^2
\frac{\Gamma(p+1)}{2^p}
\sum_{n=1}^\infty\frac{|(-1)^n-1|^2}{n^{p+1}}\\
&=
\left(\int_{[\delta,1-\delta]}\frac1t\,d\mu(t)\right)^2
\|L\|_{Q_p,*}^2.
\end{align*}
For every compact operator $K:Q_p\to Q_p$, Lemma~\ref{lem:Gamma-test-weak-null}
gives $\|Kh_{\varepsilon_j}\|_{Q_p}\to0$. Since
$\|h_\varepsilon\|_{Q_p}\le\|L\|_{Q_p,*}$, it follows that
\begin{equation*}
\|\Gamma_\mu-K\|_{Q_p\to Q_p}\ge
\liminf_{\varepsilon\to 0}
\frac{\|(\Gamma_\mu-K)h_\varepsilon\|_{Q_p}}
{\|L\|_{Q_p,*}}\ge \int_{[\delta,1-\delta]}\frac1t d\mu(t)
-\|\Gamma_{\mu_2}\|_{Q_p\to Q_p}.
\end{equation*}
Letting $\delta\to 0$ and taking the infimum over all compact
$K$ yields
\[
\|\Gamma_\mu\|_{e,Q_p}
\ge \int_{(0,1)}\frac1t\,d\mu(t).
\]
Together with~\eqref{eq:Gamma-Qp-ess-upper}, this proves
\eqref{eq:Hmu-ess-norm}.
\end{proof}

\begin{proof}[Proof of Theorem~\ref{thm:gamma-bloch}]
We first prove the essential norm formula~\eqref{eq:gamma-bloch-ess}.
Condition~\eqref{eq:Hmu-bounded-cond} implies $\mu(\{0\})=0$.
Fix $p>1$, we have $\B=Q_p$. Lemma~\ref{lem:well-defined}
allows us to differentiate the integral representation for every $f\in\B$.
This gives
\begin{equation}\label{eq:gamma-deriv}
(\Gamma_\mu f)'(z)
=
\int_{(0,1)}
\frac{1-t}{(1-(1-t)z)^2}f(\phi_t(z))\,d\mu(t)
+
\int_{(0,1)}
\frac{t(1-t)}{(1-(1-t)z)^3}f'(\phi_t(z))\,d\mu(t).
\end{equation}
We estimate the two terms in~\eqref{eq:gamma-deriv} separately.
For the term involving $f$, we use the following bounds for $0<t<1$
and $0\le r<1$. Specifically,
\begin{equation}\label{eq:gamma-1-bound}
\frac{(1-r^2)(1-t)}{(1-(1-t)r)^2}\le\frac2t.
\end{equation}
This follows from $1-(1-t)r\ge\max\{t,1-r\}$. For the contribution
of $A$, put
\begin{equation*}
1-\phi_t(r)=\frac{(1-t)(1-r)}{1-(1-t)r}.
\end{equation*}
Then
$A(\phi_t(r))\le\frac12\log\frac{2}{1-\phi_t(r)}$ and
$1-\phi_t(r)\log\frac{2}{1-\phi_t(r)}\le\frac2e$. Hence
\begin{equation}\label{eq:gamma-A-first-bound}
\frac{(1-r^2)(1-t)A(\phi_t(r))}
{(1-(1-t)r)^2}
\le\frac{2}{et}.
\end{equation}
For the term involving $f'$, the Schwarz--Pick lemma applied to $\phi_t$ gives
\begin{equation}\label{eq:sp-second-term}
\frac{(1-|z|^2)t(1-t)}
{|1-(1-t)z|^3(1-|\phi_t(z)|^2)}
=
\frac{(1-|z|^2)|\phi_t'(z)|}{1-|\phi_t(z)|^2}
\frac1{|1-(1-t)z|}
\le\frac1t.
\end{equation}

To obtain the upper bound in~\eqref{eq:gamma-bloch-ess}, fix
$0<\delta<1/2$ and write
$\mu=\mu_1+\mu_2$, where
$\mu_1=\mu|_{[\delta,1)}$ and $\mu_2=\mu|_{(0,\delta)}$. Define
\[
(S_\delta f)(z)
=
(\Gamma_{\mu_1}f)(0)
+
\int_0^z
\left(
\int_{[\delta,1)}
\frac{1-t}{(1-(1-t)\xi)^2}f(\phi_t(\xi))\,d\mu(t)
\right)d\xi
\]
and
\[
(U_\delta f)(z)
=
\int_0^z
\left(
\int_{[\delta,1)}
\frac{t(1-t)}{(1-(1-t)\xi)^3}
f'(\phi_t(\xi))\,d\mu(t)
\right)d\xi.
\]
By~\eqref{eq:gamma-deriv}, $\Gamma_{\mu_1}=S_\delta+U_\delta$.

To prove that $S_\delta$ is compact, let $(f_n)$ be a sequence in the
unit ball of $\B$ such that $f_n\to0$ locally uniformly on $\D$.
At the origin,
\[
 (S_\delta f_n)(0)
 =(\Gamma_{\mu_1}f_n)(0)
 =\int_{[\delta,1)}f_n(t)\,d\mu(t).
\]
By \eqref{eq:bloch-pointwise}, $|f_n(t)|\le 1+A(t)$, and this
majorant is $\mu$-integrable by \eqref{eq:Hmu-bounded-cond}.
Dominated convergence therefore gives $(S_\delta f_n)(0)\to0$.
For the Bloch seminorm, we have
\[
 (S_\delta f_n)'(z)
 =\int_{[\delta,1)}
   \frac{1-t}{(1-(1-t)z)^2}f_n(\phi_t(z))\,d\mu(t).
\]
Fix $\varepsilon>0$. To control the contribution from $t$ near $1$,
split the integral over $[\delta,1)$ at $1-\eta$, where
$0<\eta<1-\delta$ will be chosen below. Since $|\phi_t(z)|\le\phi_t(|z|)$ and
$|1-(1-t)z|\ge 1-(1-t)|z|$, estimates
\eqref{eq:gamma-1-bound} and \eqref{eq:gamma-A-first-bound} give
\[
 (1-|z|^2)\int_{(1-\eta,1)}
 \frac{(1-t)|f_n(\phi_t(z))|}{|1-(1-t)z|^2}\,d\mu(t)
 \le \left(2+\frac2e\right)
     \int_{(1-\eta,1)}\frac{d\mu(t)}{t}.
\]
By \eqref{eq:Hmu-bounded-cond}, we may choose $0<\eta<1-\delta$
so that the right-hand side is less than $\varepsilon/2$ uniformly in $n$ and $z$.
For $t\in[\delta,1-\eta]$, we have $|1-(1-t)z|\ge\delta$ and
\[
 1-|\phi_t(z)|
 \ge \frac{(1-t)(1-|z|)}{1-(1-t)|z|}
 \ge \eta(1-|z|).
\]
Hence, by \eqref{eq:bloch-pointwise},
\[
 (1-|z|^2)
 \frac{(1-t)|f_n(\phi_t(z))|}{|1-(1-t)z|^2}
 \le \frac{2(1-|z|)}{\delta^2}
 \left(1+\frac12\log\frac{2}{\eta(1-|z|)}\right).
\]
The right-hand side tends to zero as $|z|\to1$ uniformly in $n$
and $t\in[\delta,1-\eta]$. Since $\mu$ is finite, we may choose
$\rho<1$ sufficiently close to $1$ so that the integral of the
left-hand side over $[\delta,1-\eta]$ is less than
$\varepsilon/2$ whenever $\rho<|z|<1$.
For $|z|\le\rho$ and $t\in[\delta,1-\eta]$, we have
$|\phi_t(z)|\le 1-\eta(1-\rho)<1$. Thus
\begin{equation*}
\sup_{|z|\le\rho}(1-|z|^2)
 \int_{[\delta,1-\eta]}
 \frac{(1-t)|f_n(\phi_t(z))|}{|1-(1-t)z|^2}\,d\mu(t)\le
 \frac{\mu([\delta,1-\eta])}{\delta^2}
 \sup_{|w|\le 1-\eta(1-\rho)}|f_n(w)|
 \longrightarrow0.
\end{equation*}
Combining the three estimates gives
$\|S_\delta f_n\|_{\B,*}\to0$. Together with
$(S_\delta f_n)(0)\to0$, this yields $\|S_\delta f_n\|_{\B}\to0$.
The normal-family criterion now shows that $S_\delta$ is compact on $\B$.

Since $(U_\delta f)(0)=0$, estimate~\eqref{eq:sp-second-term} gives
\[
\|U_\delta f\|_{\B}
\le
\|f\|_{\B,*}\int_{[\delta,1)}\frac1t\,d\mu(t)
\le
\|f\|_{\B}\int_{(0,1)}\frac1t\,d\mu(t).
\]
For the remaining measure $\mu_2$, the equivalence of the $Q_p$ and
Bloch norms and the estimate~\eqref{eq:Hmu-norm} give
\[
\|\Gamma_{\mu_2}\|_{\B\to\B}
\mathrel{\lesssim}\|\Gamma_{\mu_2}\|_{Q_p\to Q_p}
\mathrel{\lesssim_p}
\int_{(0,\delta)}
\left(\frac1t+\log\frac{e}{1-t}\right)d\mu(t)
\longrightarrow0
\qquad(\delta\to0).
\]
Since $S_\delta$ is compact, we conclude that
\[
\|\Gamma_\mu\|_{e,\B}
\le
\|\Gamma_\mu-S_\delta\|_{\B\to\B}
\le
\|U_\delta\|_{\B\to\B}
+\|\Gamma_{\mu_2}\|_{\B\to\B}.
\]
Letting $\delta\to0$ gives
\begin{equation}\label{eq:gamma-bloch-ess-upper}
\|\Gamma_\mu\|_{e,\B}
\le\int_{(0,1)}\frac1t\,d\mu(t).
\end{equation}

For the reverse inequality, we use functions whose images under
every compact operator tend to zero in the Bloch norm. For $k\ge2$, set
\[
a_k=1-\frac1k,\qquad
b_k=1-\frac1{k^4},\qquad
s_k=1-\frac1{k^2},
\qquad
u_k(z):=A(b_kz)-A(a_kz).
\]
Each $u_k$ vanishes at the origin and is holomorphic in a neighborhood
of $\overline{\D}$. Lemma~\ref{lem:strip-bloch} gives $\|u_k\|_{\B}\le1$.
Since $a_k,b_k\to1$, $u_k\to0$ locally uniformly. Thus Lemma~\ref{lem:compact-null-seq} gives $\|Ku_k\|_{\B}\to0$ for every compact operator $K$ on $\B$.

Fix $0<\delta<1/2$. At the point $s_k$, let $w_k(t)=\phi_t(s_k)$.
Uniformly for $t\in[\delta,1-\delta]$, we have
\[
1-w_k(t)=\frac{(1-t)k^{-2}}{1-(1-t)s_k}
\asymp_\delta k^{-2}.
\]
Since $b_k>a_k$, both $u_k$ and $u_k'$ are nonnegative on $[0,1)$.
Using $b_k\to1$ together with the estimates
\[
1-b_k^2w_k(t)^2
=(1-w_k(t)^2)+(1-b_k^2)w_k(t)^2
=(1-w_k(t)^2)(1+O_\delta(k^{-2}))
\]
and
\[
\frac{a_k}{1-a_k^2w_k(t)^2}\le k,
\qquad
\frac1{1-w_k(t)^2}\asymp_\delta k^2,
\]
we obtain, uniformly for $t\in[\delta,1-\delta]$,
\[
u_k'(\phi_t(s_k))
=
\frac{1+o(1)}{1-\phi_t(s_k)^2}.
\]
Evaluate the Bloch seminorm at $s_k$. Both terms
in~\eqref{eq:gamma-deriv} are nonnegative there, so the second integral
over $[\delta,1-\delta]$ alone gives the lower bound
\[
\|\Gamma_\mu u_k\|_{\B}
\ge
\int_{[\delta,1-\delta]}
\frac{(1-s_k^2)t(1-t)}
{(1-(1-t)s_k)\bigl((1-(1-t)s_k)^2-t^2\bigr)}
(1+o(1))\,d\mu(t).
\]
For fixed $t\in(0,1)$, a direct calculation shows that
\begin{equation*}
\lim_{r\to1}
\frac{(1-r^2)t(1-t)}
{(1-(1-t)r)\bigl((1-(1-t)r)^2-t^2\bigr)}
=\frac1t.
\end{equation*}
Fatou's lemma therefore gives
\[
\liminf_{k\to\infty}\|\Gamma_\mu u_k\|_{\B}
\ge
\int_{[\delta,1-\delta]}\frac1t\,d\mu(t).
\]
For every compact $K:\B\to\B$, it follows that
\[
\|\Gamma_\mu-K\|_{\B\to\B}
\ge
\liminf_{k\to\infty}
\bigl(\|\Gamma_\mu u_k\|_{\B}-\|Ku_k\|_{\B}\bigr)
\ge
\int_{[\delta,1-\delta]}\frac1t\,d\mu(t).
\]
Let $\delta\to0$ and take the infimum over all compact $K$.
Together with~\eqref{eq:gamma-bloch-ess-upper}, this yields
the essential norm formula~\eqref{eq:gamma-bloch-ess}.

We now prove the operator norm formula~\eqref{eq:gamma-bloch-norm}.
Since $A(0)=0$ and $A'(z)=1/(1-z^2)$, we have $\|A\|_{\B}=\|A\|_{\B,*}=1$.
We first compare $\Gamma_\mu h$ with $\Gamma_\mu A$ for functions
$h\in\B$ that vanish at the origin.

Fix $z\in\D$, set $r=|z|$. For $0<t<1$ we have $|1-(1-t)z|\ge 1-(1-t)r>t$ and
$|\phi_t(z)|\le\phi_t(r)$. For such $h$, the growth estimate
\eqref{eq:bloch-pointwise} and the definition of $\|h\|_{\B,*}$ give
\[
|h(\phi_t(z))|\le\|h\|_{\B,*}A(\phi_t(r)),\qquad
|h'(\phi_t(z))|\le\frac{\|h\|_{\B,*}}{1-\phi_t(r)^2}.
\]
Substituting into~\eqref{eq:gamma-deriv} yields
\[
|(\Gamma_\mu h)'(z)|
\le\|h\|_{\B,*}\int_{(0,1)}
\left(\frac{(1-t)A(\phi_t(r))}{(1-(1-t)r)^2}
+\frac{t(1-t)A'(\phi_t(r))}{(1-(1-t)r)^3}\right)d\mu(t)
=\|h\|_{\B,*}(\Gamma_\mu A)'(r).
\]
At the origin, 
\begin{equation*}
|(\Gamma_\mu h)(0)|\le
\|h\|_{\B,*}\int_{(0,1)}A(t)\,d\mu(t).
\end{equation*}
Taking $h=A$ in the derivative estimate and using
$\|A\|_{\mathcal B,*}=1$, we obtain
\[
|(\Gamma_\mu A)'(z)| \leq (\Gamma_\mu A)'(r),
\qquad |z|=r,\quad 0\leq r<1.
\]
Since $(\Gamma_\mu A)'(r)\geq 0$, equality holds at $z=r$. Hence
\[
\max_{|z|=r}|(\Gamma_\mu A)'(z)|=(\Gamma_\mu A)'(r).
\]
It follows that
\[
\|\Gamma_\mu A\|_{\mathcal B,*}
= \sup_{0\leq r<1}(1-r^2)\max_{|z|=r}|(\Gamma_\mu A)'(z)|
= \sup_{0\leq r<1}(1-r^2)(\Gamma_\mu A)'(r).
\]
For real $r$, we have
\[
(1-r^2)\frac{t(1-t)A'(\phi_t(r))}{(1-(1-t)r)^3}
=\frac{t(1+r)}{(1-(1-t)r)(1-(1-t)r+t)}
=\frac{(1+r)\phi_t(r)}{1+t-(1-t)r}.
\]
For each $t\in(0,1)$, the last expression tends to $1/t$ as
$r\to1$. Since both terms in the radial integrand are nonnegative,
Fatou's lemma gives
\begin{equation*}
\|\Gamma_\mu A\|_{\B,*}
\ge \liminf_{r\to 1}(1-r^2)(\Gamma_\mu A)'(r)
\ge \int_{(0,1)}\frac{1}{t}\,d\mu(t).
\end{equation*}
To extend the estimate to functions with arbitrary value at the
origin, we estimate $\|\Gamma_\mu 1\|_{\B}$. Since
\[
(1-(1-t)r)^2-t(2-t)(1-r^2)=(r-(1-t))^2,
\]
we have
\[
(1-r^2)\frac{1-t}{|1-(1-t)z|^2}
\le\frac{1-t}{t(2-t)}
\le\frac{1-t}{t}.
\]
Using $(\Gamma_\mu 1)(0)=\mu((0,1))$, we conclude that
\[
\|\Gamma_\mu 1\|_{\B}
\le\int_{(0,1)}\left(1+\frac{1-t}{t}\right)d\mu(t)
=\int_{(0,1)}\frac{1}{t}d\mu(t)
\le\|\Gamma_\mu A\|_{\B,*}.
\]
For arbitrary $f\in\B$, apply the estimates above to $h=f-f(0)$.
Since $\|h\|_{\B,*}=\|f\|_{\B,*}$,
\begin{equation*}
\|\Gamma_\mu f\|_{\B}\le |f(0)|\,\|\Gamma_\mu 1\|_{\B}+\|f\|_{\B,*}\|\Gamma_\mu A\|_{\B}\le \|f\|_{\B}\|\Gamma_\mu A\|_{\B}.
\end{equation*}
Since $\|A\|_{\B}=1$, equality in the operator norm estimate is
attained at $f=A$. Adding $(\Gamma_\mu A)(0)=\int_{(0,1)}A(t)\,d\mu(t)$
to the radial seminorm gives the explicit formula
in~\eqref{eq:gamma-bloch-norm}.
\end{proof}

\begin{proof}[Proof of Theorem~\ref{thm:main1}]
Assume first that \eqref{eq:bounded} holds. Since
\[
 \int_{[0,1)}\frac{1}{t}\,d\mu(t)<\infty,
\]
we have $\mu(\{0\})=0$, so all integrals with respect to $\mu$ restrict to $(0,1)$. By Lemma~\ref{lem:int-rep}, $\mathcal{E}(\mu)<\infty$, then  \eqref{eq:int-rep} holds on $\Dir$, and
\begin{equation}\label{eq:proof-orig}
 |(\Gamma_\mu f)(0)|\le\mathcal{E}(\mu)^{1/2}\|f\|_{\Dir}, \qquad f\in\Dir.
\end{equation}
For $f\in\Dir$, set $F(w)=wf(w)$. Using $\phi_t(z)=\frac{t}{1-(1-t)z}$, for every $0<t<1$ and $z\in\D$ we have
\begin{align*}
 T_t f(z)
 &=\frac{f(\phi_t(z))}{1-(1-t)z}
  =\frac{1}{t}\cdot\frac{t}{1-(1-t)z}\,f(\phi_t(z))\\
 &=\frac{1}{t}\,\phi_t(z)f(\phi_t(z))
  =\frac{1}{t}(F\circ\phi_t)(z).
\end{align*}
Since $\phi_t:\D\to\D$ is univalent and analytic, Lemma~\ref{lem:univalent} and Lemma~\ref{lem:shift} yield
\[
 \Dir(T_t f)^{1/2}
 =\frac{1}{t}\Dir(F\circ\phi_t)^{1/2}
 \le\frac{1}{t}\Dir(F)^{1/2}
 =\frac{1}{t}\|f\|_{\Dir}.
\]
By Lemma~\ref{lem:int-rep}, 
\[
 (\Gamma_\mu f)'(z)=\int_{(0,1)}(T_t f)'(z)\,d\mu(t), \qquad z\in\D.
\]
Applying Minkowski's inequality in $L^2(\D,dA)$, we obtain
\begin{align}\label{eq:proof-semi}
 \Dir(\Gamma_\mu f)^{1/2}
 &=\left(\int_{\D}\left|\int_{(0,1)}(T_t f)'(z)\,d\mu(t)\right|^2 dA(z)\right)^{1/2}\nonumber\\
 &\le\int_{(0,1)}\left(\int_{\D}|(T_t f)'(z)|^2 dA(z)\right)^{1/2}d\mu(t)\nonumber\\
 &=\int_{(0,1)}\Dir(T_t f)^{1/2}\,d\mu(t)
  \le\left(\int_{(0,1)}\frac{1}{t}\,d\mu(t)\right)\|f\|_{\Dir}.
\end{align}
For  $g(z)=\sum_{n=0}^{\infty}b_n z^n$ with $\Dir(g)<\infty$, since $1\le n$ for all $n\ge 1$, we have
\begin{align*}
 \|g\|_{H^2}^2
 &=|b_0|^2+\sum_{n=1}^{\infty}|b_n|^2
  \le|g(0)|^2+\sum_{n=1}^{\infty}n\,|b_n|^2
  =|g(0)|^2+\Dir(g),\\
 \|g\|_{\Dir}^2
 &=\|g\|_{H^2}^2+\Dir(g)
  \le|g(0)|^2+2\Dir(g).
\end{align*}
Taking $g=\Gamma_\mu f$ and substituting \eqref{eq:proof-orig} and \eqref{eq:proof-semi} gives
\begin{align}\label{eq:proof-upper}
 \|\Gamma_\mu f\|_{\Dir}^2
 &\le|(\Gamma_\mu f)(0)|^2+2\Dir(\Gamma_\mu f)\nonumber\\
 &\le\mathcal{E}(\mu)\|f\|_{\Dir}^2
  +2\left(\int_{(0,1)}\frac{1}{t}\,d\mu(t)\right)^2\|f\|_{\Dir}^2\nonumber\\
 &=\left(\mathcal{E}(\mu)+2\left(\int_{(0,1)}\frac{1}{t}\,d\mu(t)\right)^2\right)\|f\|_{\Dir}^2.
\end{align}
Thus $\Gamma_\mu$ is bounded on $\Dir$, and the upper bound in \eqref{eq:norm-comp} holds.

Conversely, suppose that $\Gamma_\mu$ is bounded on $\Dir$. Since $\Dir\subset H(\D)$ and
\[
 |g(0)|^2\le\sum_{n=0}^{\infty}|b_n|^2=\|g\|_{H^2}^2\le\|g\|_{\Dir}^2,
 \qquad g(z)=\sum_{n=0}^{\infty}b_n z^n\in\Dir,
\]
Lemma~\ref{lem:int-rep} shows that \eqref{eq:energy-cond} holds, $\mathcal{E}(\mu)<\infty$, and
\begin{equation}\label{eq:proof-lower-E}
 \mathcal{E}(\mu)^{1/2}
 =\sup_{\|f\|_{\Dir}\le 1}|(\Gamma_\mu f)(0)|
 \le\sup_{\|f\|_{\Dir}\le 1}\|\Gamma_\mu f\|_{\Dir}
 =\|\Gamma_\mu\|_{\Dir\to\Dir}.
\end{equation}
For $1\in\Dir$ ($\|1\|_{\Dir}=1$), boundedness gives $\Dir(\Gamma_\mu 1)\le\|\Gamma_\mu 1\|_{\Dir}^2\le\|\Gamma_\mu\|_{\Dir\to\Dir}^2<\infty$. On the other hand,
\[
 \gamma_{n,0}=\int_{[0,1)}(1-t)^n\,d\mu(t)
 \ge\int_{\{0\}}(1-t)^n\,d\mu(t)
 =\mu(\{0\}), \qquad n\ge 0.
\]
If $\mu(\{0\})>0$, then
\[
 \Dir(\Gamma_\mu 1)=\sum_{n=1}^{\infty}n\gamma_{n,0}^2
 \ge\mu(\{0\})^2\sum_{n=1}^{\infty}n=\infty,
\]
contradicting $\Gamma_\mu 1\in\Dir$. Therefore $\mu(\{0\})=0$.

Fix $0<\delta<1/2$, and let $h_r^{\Dir}(z)=\sum_{k=1}^{\infty}a_k z^k\in\Dir$ be defined by \eqref{eq:hr-def} with $a_k=\frac{r^k}{kL_r}>0$. Expanding $(1-(1-t)z)^{-k-1}$ gives
\begin{align*}
 T_t h_r^{\Dir}(z)
 &=\sum_{k=1}^{\infty}a_k\frac{t^k}{(1-(1-t)z)^{k+1}}\\
 &=\sum_{n=0}^{\infty}\left(\sum_{k=1}^{\infty}\binom{n+k}{k}(1-t)^n t^k a_k\right)z^n,
\end{align*}
so $[z^n](T_t h_r^{\Dir})\ge 0$ for all $n\ge 0$ and $t\in(0,1)$. Since $\mu\ge 0$ and $[\delta,1-\delta]\subset(0,1)$, we have
\begin{align*}
 [z^n](\Gamma_\mu h_r^{\Dir})
 &=\int_{(0,1)}[z^n](T_t h_r^{\Dir})\,d\mu(t)\\
 &\ge\int_{[\delta,1-\delta]}[z^n](T_t h_r^{\Dir})\,d\mu(t)
  =[z^n]\!\left(\int_{[\delta,1-\delta]}T_t h_r^{\Dir}\,d\mu(t)\right)\ge 0,
 \qquad n\ge 1.
\end{align*}
Hence
\begin{align}\label{eq:proof-trunc}
 \Dir(\Gamma_\mu h_r^{\Dir})^{1/2}
 &=\left(\sum_{n=1}^{\infty}n\,\bigl|[z^n](\Gamma_\mu h_r^{\Dir})\bigr|^2\right)^{1/2}\nonumber\\
 &\ge\left(\sum_{n=1}^{\infty}n\,\left|[z^n]\!\left(\int_{[\delta,1-\delta]}T_t h_r^{\Dir}\,d\mu(t)\right)\right|^2\right)^{1/2}\nonumber\\
 &=\Dir\!\left(\int_{[\delta,1-\delta]}T_t h_r^{\Dir}\,d\mu(t)\right)^{1/2}.
\end{align}
Using $\|\Gamma_\mu h_r^{\Dir}\|_{\Dir}\ge\Dir(\Gamma_\mu h_r^{\Dir})^{1/2}$ together with \eqref{eq:proof-trunc} and Lemma~\ref{lem:test-hr}(i), (iii), we obtain
\begin{align*}
 \|\Gamma_\mu\|_{\Dir\to\Dir}
 &\ge\liminf_{r\to 1}\frac{\|\Gamma_\mu h_r^{\Dir}\|_{\Dir}}{\|h_r^{\Dir}\|_{\Dir}}
  \ge\liminf_{r\to 1}\frac{\Dir(\Gamma_\mu h_r^{\Dir})^{1/2}}{\|h_r^{\Dir}\|_{\Dir}}\\
 &\ge\lim_{r\to 1}\frac{\Dir\!\left(\int_{[\delta,1-\delta]}T_t h_r^{\Dir}\,d\mu(t)\right)^{1/2}}{\|h_r^{\Dir}\|_{\Dir}}
  =\int_{[\delta,1-\delta]}\frac{1}{t}\,d\mu(t).
\end{align*}
Letting $\delta\to 0^+$ by the monotone convergence theorem gives
\begin{equation}\label{eq:proof-lower-inv}
 \int_{(0,1)}\frac{1}{t}\,d\mu(t)
 =\lim_{\delta\to 0^+}\int_{[\delta,1-\delta]}\frac{1}{t}\,d\mu(t)
 \le\|\Gamma_\mu\|_{\Dir\to\Dir}.
\end{equation}
Combining \eqref{eq:proof-upper}, \eqref{eq:proof-lower-E}, and \eqref{eq:proof-lower-inv} proves \eqref{eq:bounded} and \eqref{eq:norm-comp}.

Next, assume that \eqref{eq:bounded} holds. For each integer $N\ge 1$, let $S_N:\Dir\to\Dir$ define:
\[
 (S_N g)(z)=\sum_{n=0}^{N}b_n z^n,
 \qquad g(z)=\sum_{n=0}^{\infty}b_n z^n\in\Dir.
\]
Since
\[
 \operatorname{ran}(S_N\Gamma_\mu)\subset\operatorname{span}\{1,z,\dots,z^N\}
 \implies\operatorname{rank}(S_N\Gamma_\mu)\le N+1<\infty,
\]
the operator $S_N\Gamma_\mu$ is compact on $\Dir$. For any $f\in\Dir$,
\[
 ((I-S_N)\Gamma_\mu f)(z)=\sum_{n=N+1}^{\infty}[z^n](\Gamma_\mu f)\,z^n.
\]
For $n\ge N+1$, we have $n+1=n\bigl(1+\frac{1}{n}\bigr)\le n\bigl(1+\frac{1}{N+1}\bigr)$, and hence
\begin{align*}
 \|(\Gamma_\mu-S_N\Gamma_\mu)f\|_{\Dir}^2
 &=\sum_{n=N+1}^{\infty}(n+1)\,\bigl|[z^n](\Gamma_\mu f)\bigr|^2\\
 &\le\left(1+\frac{1}{N+1}\right)\sum_{n=N+1}^{\infty}n\,\bigl|[z^n](\Gamma_\mu f)\bigr|^2\\
 &\le\left(1+\frac{1}{N+1}\right)\sum_{n=1}^{\infty}n\,\bigl|[z^n](\Gamma_\mu f)\bigr|^2\\
 &=\left(1+\frac{1}{N+1}\right)\Dir(\Gamma_\mu f).
\end{align*}
Applying \eqref{eq:proof-semi} yields
\[
 \|(\Gamma_\mu-S_N\Gamma_\mu)f\|_{\Dir}
 \le\sqrt{1+\frac{1}{N+1}}\left(\int_{(0,1)}\frac{1}{t}\,d\mu(t)\right)\|f\|_{\Dir},
 \qquad f\in\Dir.
\]
Taking the supremum over $\|f\|_{\Dir}\le 1$ and letting $N\to\infty$, we obtain
\begin{align}\label{eq:ess-upper}
 \|\Gamma_\mu\|_{e,\Dir}
 &\le\|\Gamma_\mu-S_N\Gamma_\mu\|_{\Dir\to\Dir}
  =\sup_{\|f\|_{\Dir}\le 1}\|(\Gamma_\mu-S_N\Gamma_\mu)f\|_{\Dir}\nonumber\\
 &\le\sqrt{1+\frac{1}{N+1}}\int_{(0,1)}\frac{1}{t}\,d\mu(t)
  \longrightarrow\int_{(0,1)}\frac{1}{t}\,d\mu(t) \qquad (N\to\infty).
\end{align}

For the reverse inequality, let $K\in\mathcal{L}(\Dir)$ be any compact operator, and let $h_r^{\Dir}$ be given by \eqref{eq:hr-def}. By Lemma~\ref{lem:test-hr}(ii), $h_r^{\Dir}\to 0$ weakly in $\Dir$ as $r\to 1$, so compactness of $K$ yields
\[
 \|Kh_r^{\Dir}\|_{\Dir}\longrightarrow 0 \qquad (r\to 1).
\]
Fix $0<\delta<1/2$. By the triangle inequality,
\[
 \|(\Gamma_\mu-K)h_r^{\Dir}\|_{\Dir}
 \ge\|\Gamma_\mu h_r^{\Dir}\|_{\Dir}-\|Kh_r^{\Dir}\|_{\Dir}.
\]
Applying \eqref{eq:proof-trunc} together with Lemma~\ref{lem:test-hr}(i) and (iii), we obtain
\begin{align*}
 \|\Gamma_\mu-K\|_{\Dir\to\Dir}
 &\ge\liminf_{r\to 1}\frac{\|(\Gamma_\mu-K)h_r^{\Dir}\|_{\Dir}}{\|h_r^{\Dir}\|_{\Dir}}\\
 &\ge\liminf_{r\to 1}\left(\frac{\|\Gamma_\mu h_r^{\Dir}\|_{\Dir}}{\|h_r^{\Dir}\|_{\Dir}}
  -\frac{\|Kh_r^{\Dir}\|_{\Dir}}{\|h_r^{\Dir}\|_{\Dir}}\right)\\
 &=\liminf_{r\to 1}\frac{\|\Gamma_\mu h_r^{\Dir}\|_{\Dir}}{\|h_r^{\Dir}\|_{\Dir}}
  \ge\liminf_{r\to 1}\frac{\Dir(\Gamma_\mu h_r^{\Dir})^{1/2}}{\|h_r^{\Dir}\|_{\Dir}}\\
 &\ge\lim_{r\to 1}\frac{\Dir\!\left(\int_{[\delta,1-\delta]}T_t h_r^{\Dir}\,d\mu(t)\right)^{1/2}}{\|h_r^{\Dir}\|_{\Dir}}
  =\int_{[\delta,1-\delta]}\frac{1}{t}\,d\mu(t).
\end{align*}
Letting $\delta\to 0^+$ by the monotone convergence theorem and taking the infimum over all compact operators $K\in\mathcal{L}(\Dir)$ gives
\[
 \|\Gamma_\mu\|_{e,\Dir}
 =\inf_{K\text{ compact}}\|\Gamma_\mu-K\|_{\Dir\to\Dir}
 \ge\lim_{\delta\to 0^+}\int_{[\delta,1-\delta]}\frac{1}{t}\,d\mu(t)
 =\int_{(0,1)}\frac{1}{t}\,d\mu(t).
\]
Together with \eqref{eq:ess-upper}, this proves \eqref{eq:ess-Dir}.

Finally, since the space of compact operators on $\Dir$ is closed in the operator norm, $t^{-1}>0$ on $(0,1)$, $\mu\ge 0$, and $\mu(\{0\})=0$, it follows from \eqref{eq:ess-Dir} that
\begin{align*}
 \Gamma_\mu\text{ is compact on }\Dir
 &\iff \|\Gamma_\mu\|_{e,\Dir}=0\\
 &\iff \int_{(0,1)}\frac{1}{t}\,d\mu(t)=0\\
 &\iff \mu((0,1))=0\\
 &\iff \mu=0.
\end{align*}
This completes the proof.
\end{proof}

\bigskip

\noindent\textbf{Data Availability.} Data sharing is not applicable for this article as no datasets were generated or analyzed during the current study.
\medskip

 \noindent\textbf{Funding.}   Not applicable.
 
 \bigskip

\noindent\textbf{Conflict of interest.} The authors declare no competing interests.


\bigskip
 
\begin{thebibliography}{99}

\bibitem{ARSW2019}
N.~Arcozzi, R.~Rochberg, E.~T.~Sawyer and B.~D.~Wick,
\emph{The Dirichlet Space and Related Function Spaces},
Mathematical Surveys and Monographs, Vol.~239, Amer.\ Math.\ Soc., Providence, RI, 2019.

\bibitem{AulaskariXiaoZhao1995}
R.~Aulaskari, J.~Xiao and R.~Zhao,
\emph{On subspaces and subsets of BMOA and UBC},
Analysis \textbf{15} (1995), 101--121.

\bibitem{AulaskariStegengaXiao1996}
R.~Aulaskari, D.~A. Stegenga and J.~Xiao,
\emph{Some subclasses of BMOA and their characterization in terms of Carleson measures},
Rocky Mountain J. Math. \textbf{26} (1996), 485--506.

\bibitem{Bellavita2024PAMS}
C.~Bellavita, N.~Chalmoukis, V.~Daskalogiannis and G.~Stylogiannis,
\emph{Generalized Hilbert operators arising from Hausdorff matrices},
Proc. Amer. Math. Soc. \textbf{152} (2024), 4759--4773.

\bibitem{Bellavita2025JFA}
C.~Bellavita, V.~Daskalogiannis, S.~Miihkinen, D.~Norrbo, G.~Stylogiannis and J.~A.~Virtanen,
\emph{Generalized Hilbert matrix operators acting on Bergman spaces},
J. Funct. Anal. \textbf{288} (2025), 110856.

\bibitem{BellavitaStylogiannis2025}
C.~Bellavita and G.~Stylogiannis,
\emph{Hilbert matrix operator acting between conformally invariant spaces},
Canad. Math. Bull. \textbf{68} (2025), 550--567.

\bibitem{BozinKarapetrovic2018}
V.~Bo\v zin and B.~Karapetrovi\'c,
\emph{Norm of the Hilbert matrix on Bergman spaces},
J. Funct. Anal. \textbf{274} (2018), 525--543.

\bibitem{Chatzifountas2014}
C.~Chatzifountas, D.~Girela and J.~\'A. Pel\'aez,
\emph{A generalized Hilbert matrix acting on Hardy spaces},
J. Math. Anal. Appl. \textbf{413} (2014), 154--168.

\bibitem{Dai2024}
J.~Dai,
\emph{On the norm of the Hilbert matrix operator on weighted Bergman spaces},
J. Funct. Anal. \textbf{287} (2024), 110587.

\bibitem{Diamantopoulos2004}
E.~Diamantopoulos,
\emph{Hilbert matrix on Bergman spaces},
Illinois J. Math. \textbf{48} (2004), 1067--1078.

\bibitem{DiamantopoulosSiskakis2000}
E.~Diamantopoulos and A.~G. Siskakis,
\emph{Composition operators and the Hilbert matrix},
Studia Math. \textbf{140} (2000), 191--198.

\bibitem{DostanicJevticVukotic2008}
M.~Dostani\'c, M.~Jevti\'c and D.~Vukoti\'c,
\emph{Norm of the Hilbert matrix on Bergman and Hardy spaces and a theorem of Nehari type},
J. Funct. Anal. \textbf{254} (2008), 2800--2815.

\bibitem{EKMR2014}
O.~El-Fallah, K.~Kellay, J.~Mashreghi and T.~Ransford,
\emph{A Primer on the Dirichlet Space},
Cambridge Tracts in Mathematics, Vol.~203, Cambridge University Press, Cambridge, 2014.

\bibitem{GalanopoulosSiskakis2001}
P.~Galanopoulos and A.~G. Siskakis,
\emph{Hausdorff matrices and composition operators},
Illinois J. Math. \textbf{45} (2001), 757--773.

\bibitem{GalanopoulosPapadimitrakis2006}
P.~Galanopoulos and M.~Papadimitrakis,
\emph{Hausdorff and quasi-Hausdorff matrices on spaces of analytic functions},
Canad. J. Math. \textbf{58} (2006), 548--579.

\bibitem{Girela2018}
D.~Girela and N.~Merch\'an,
\emph{A generalized Hilbert operator acting on conformally invariant spaces},
Banach J. Math. Anal. \textbf{12} (2018), 374--398.


\bibitem{HuYe2025}
H.~Hu and S.~Ye,
\emph{Norm of the Hilbert matrix operator between some spaces of analytic functions},
J. Geom. Anal. \textbf{35} (2025), 184.

\bibitem{JevticKarapetrovic2017}
M.~Jevti\'c and B.~Karapetrovi\'c,
\emph{Hilbert matrix on spaces of Bergman-type},
J. Math. Anal. Appl. \textbf{453} (2017), 241--254.

\bibitem{KayumovWirths2019}
I.~R. Kayumov and K.-J. Wirths,
\emph{Coefficients problems for Bloch functions},
Anal. Math. Phys. \textbf{9} (2019), 1069--1085.

\bibitem{LanuchaNowakPavlovic2012}
B.~{\L}anucha, M.~Nowak and M.~Pavlovi\'c,
\emph{Hilbert matrix operator on spaces of analytic functions},
Ann. Acad. Sci. Fenn. Math. \textbf{37} (2012), 161--174.

\bibitem{WulanZhu2017}
H.~Wulan and K.~Zhu,
\emph{M\"obius Invariant $Q_K$ Spaces},
Springer, Cham, 2017.

\bibitem{Xiao2006}
J.~Xiao,
\emph{Geometric $Q_p$ Functions},
Frontiers in Mathematics, Birkh\"auser, Basel, 2006.


\bibitem{DU1977}
J.~Diestel and J.~J.~Uhl, Jr.,
\emph{Vector Measures},
Mathematical Surveys, No.~15, Amer.\ Math.\ Soc., Providence, RI, 1977.

\bibitem{GP2010}
P.~Galanopoulos and J.~\'A.~Pel\'aez,
\emph{A Hankel matrix acting on Hardy and Bergman spaces},
Studia Math.\ \textbf{200} (2010), 201--220.

\bibitem{LZ2018}
S.~Li and J.~Zhou,
\emph{Essential norm of generalized Hilbert matrix from Bloch type spaces to $\mathrm{BMOA}$ and Bloch space},
AIMS Math.\ \textbf{6} (2021), 3305--3318.

\bibitem{Zhu2007}
K.~Zhu,
\emph{Operator Theory in Function Spaces}, 2nd ed.,
Mathematical Surveys and Monographs, Vol.~138, Amer.\ Math.\ Soc., Providence, RI, 2007.

\end{thebibliography}
\end{document}